%% file: stability-without-extremizers.tex
\documentclass[10pt,a4paper,reqno]{amsart}

\usepackage[british]{babel}
\usepackage{csquotes}
\usepackage{epsfig}
\usepackage{amsmath}
\usepackage{bbm}
\numberwithin{equation}{section}
\usepackage[hidelinks]{hyperref}

\usepackage[left=2.5cm,right=2.5cm,top=2.5cm,bottom=2.5cm,footskip=1.5cm,headsep=1cm]{geometry}
\usepackage{appendix}
\usepackage{thmtools}

\usepackage{ascmac}

\newcommand{\interior}[1]{%
  {\kern0pt#1}^{\mathrm{o}}%
}

\input{comands}

\begin{document}

\title[Quantitative stability without optimizers]{Quantitative stability without optimizers:\\ sharp Gaussian approximation\\ for Brascamp-Lieb inequalities}

\author[B. Ammari]{Bader Ammari}
\address[]{Department of Mathematics, ETH Z\"{u}rich, R\"{a}mistrasse 101, CH-8092 Z\"{u}rich, Switzerland}
\email{bader.ammari@math.ethz.ch}

\author[A. Figalli]{Alessio Figalli}
\address[]{Department of Mathematics, ETH Z\"{u}rich, R\"{a}mistrasse 101, CH-8092 Z\"{u}rich, Switzerland}
\email{alessio.figalli@math.ethz.ch}

\begin{abstract}
We prove a sharp quantitative stability theorem for forward Brascamp-Lieb inequalities that applies even when the sharp constant is unattained. Answering a question of Bennett and Tao \cite{Bennett_Tao}, we show that every normalized extremizing sequence for a finite datum approaches the Gaussian family in $L^1$ if and only if the datum has no two nested critical subspaces whose dimensions differ by one.
Our stability result is both quantitative and sharp:
under the condition stated above, every tuple of probability densities with deficit $\delta>0$ lies within Hellinger distance $C\sqrt{\delta}$ of a Gaussian tuple with deficit at most $C\delta$.
\end{abstract}

\maketitle

\vspace{0.2cm}

\vspace{0.2cm}
\vspace{0.5cm}

\section{Introduction}
Given a geometric or functional inequality, one usually begins by determining the sharp constant and characterizing the cases of equality. Then, once the optimizers are known, the stability question is whether a function or a set that nearly attains equality must be close to one of them (up to the symmetries of the inequality), and a quantitative stability estimate bounds this distance in terms of the deficit (i.e., the gap between the two sides of the inequality, after normalization).

This question has been studied extensively. For the critical Sobolev
inequality, the question posed in \cite{Brezis_Lieb} was answered in
\cite{Bianchi_Egnell}, where the deficit was shown to control the squared
$\dot W^{1,2}$-distance to the manifold of optimizers. For quantitative
estimates in $\dot W^{1,p}$, see
\cite{Cianchi_Fusco_Maggi_Pratelli,Figalli_Neumayer,Figalli_Zhang},
and for related results on Gagliardo-Nirenberg and logarithmic Sobolev
inequalities, see \cite{Carlen_Figalli,Dolbeault_Esteban_Figalli_Frank_Loss}.
On the geometric side, the sharp quantitative isoperimetric inequality
states that the normalized perimeter deficit controls the square of the
Fraenkel asymmetry, namely the least relative volume of the symmetric
difference between the set and a ball of the same volume. Following earlier
estimates for nearly spherical sets \cite{Fuglede} and for general sets
\cite{Hall}, the sharp inequality was first proved in
\cite{Fusco_Maggi_Pratelli}, with alternative proofs given in
\cite{Figalli_Maggi_Pratelli,Cicalese_Leonardi}. 
We also refer to \cite{Figalli_Maggi_Pratelli_BM,Figalli_Jerison,VanHintum_Spink_Tiba,Figalli_Tiba_VH}
for the Brunn-Minkowski inequality and to
\cite{Ball_Boroczky,Karoly_Alessio_Joao,Figalli_Tiba_VH3} for its
functional extensions. Finally, particularly close to the present setting is
Young's convolution inequality on Euclidean space, where the deficit
controls the distance to Gaussian extremizers \cite{Christ_Young2}.

\smallskip 

In this work, we propose a new formulation of quantitative stability for inequalities whose sharp constant may be unattained. Our starting point is a family of profiles within which the optimal value can be approached, and we ask whether the deficit of an arbitrary near-optimizer controls both its distance to a profile in this family and the deficit of that same profile.

To put things into formulas, let $E$ be a functional bounded below on a metric space $(X,d)$, set $m=\inf_X E$, $\delta(u)=E(u)-m$, and fix a family $\mathcal P\subset X$ such that $\inf_{\mathcal P}E=m$. Then, we look for constants $C,\alpha>0$ such that, for every $u\in X$ with $\delta(u)\ll 1,$ there exists $v\in\mathcal P$ satisfying
\[
    d(u,v)^\alpha+\delta(v)\le C\,\delta(u).
\]
When $E$ admits minimizers and $\mathcal P$ is the family of minimizers, $\delta(v)=0$ and we recover the usual formulation of quantitative stability. However, when $m$ is unattained, the two terms together show that every minimizing sequence $(u_k)_{k\in \mathbb N}$ can be approximated by a minimizing sequence $(v_k)_{k\in \mathbb N}$ in $\mathcal P$ with $d(u_k,v_k)\lesssim \delta(u_k)^{1/\alpha}$.

In this paper we investigate this stability question for the forward Brascamp-Lieb inequalities taking $\mathcal P$ to be the family of Gaussian tuples, and we characterize the finite data for which the estimate holds with the optimal exponent $\alpha=2$ in Hellinger distance.

\subsection{Brascamp-Lieb inequalities and Gaussian stability}

The forward Brascamp-Lieb inequalities are of the form $$\int_H \prod_{j=1}^m f_j(C_jx)^{p_j}\, dx \le \mathrm{BL}(\mathbf{C},p)\prod_{j=1}^m \Big(\int_{H_j}f_j\Big)^{p_j},$$ where $\mathbf{C}=(C_1,\ldots,C_m)$, $p=(p_1,\ldots,p_m)$ with $p_j>0$, $H,H_1,\ldots,H_m$ are finite-dimensional Euclidean spaces, $C_j:H \rightarrow H_j$ are linear surjective maps, and $f_j:H_j \to \R$ are non-negative functions. Thanks to Lieb in \cite{Lieb}, the optimal constant $$0<\mathrm{BL}(\mathbf{C},p) \le +\infty,$$ usually referred to as the Brascamp-Lieb constant, is saturated by Gaussians. 

Although the Brascamp-Lieb constant is completely determined by Gaussian inputs, the Gaussian saturation does not necessarily describe the structure of arbitrary near-extremizers. Thus, {\it Gaussian stability} asks for the statement that every normalized tuple with sufficiently small deficit must be close, component-wise in $L^1$, to a tuple of Gaussian densities.

In \cite{BCCT} the authors established, among other important structural facts, the necessary and sufficient conditions for the Brascamp-Lieb constant to be finite: $\mathrm{BL}(\mathbf{C},p)$ is finite if and only if $$\dim(H)=\sum_{i=1}^m p_i\dim(H_i), \quad \dim(V) \le \sum_{i=1}^m p_i\dim(C_iV) \text{ for all subspaces } V \subset H.$$ 
Note that if the Brascamp-Lieb constant is finite, the exponents $p_i>0$ should be less or equal than $1$. Indeed, applying the dimension inequality to $\ker(C_i)$, so that $$\dim(H)-\dim(H_i) \le \sum_{j \ne i}p_j\dim(C_j\ker(C_i)) \le \dim(H)-p_i\dim(H_i) \quad \forall\, 1 \le i \le m,$$ 
we deduce that $p_j \leq 1$ for all $j=1,\ldots,m$.

Critical subspaces play a crucial role in the structural theory of Brascamp-Lieb datum. They were first introduced in the context of the rank-one problem in \cite{CLL} and then stated in \cite{BCCT} for the general case. We say that $V \subset H$ is {\it critical} when equality holds in the dimension inequality, \textit{i.e.} $$\dim(V)=\sum_{i=1}^m p_i\dim(C_iV).$$ In particular, $\{0\}$ and $H$ are always critical subspaces. 

\smallskip

The stability of several special Brascamp-Lieb inequalities has been studied in \cite{Aldaz} and mainly in \cite{Christ_HausdorffYoung,Christ_Young,Christ_Young2}, as well as \cite{Karoly_Fodor_Hug} in a more general setting. The first general study of Gaussian stability of Brascamp-Lieb inequalities was conducted in \cite{Bennett_Christ}, where the authors proved a quantitative stability statement with respect to (uncentered) Gaussians for any Brascamp-Lieb data $(\mathbf{C},p)$ with $\frac12<p_i<1$ for any $1 \le i \le m$ and derived a qualitative stability statement with respect to extremizers for any simple\footnote{A Brascamp-Lieb datum $(\mathbf{C},p)$ is simple if its only critical subspaces are $\{0\}$ and $H.$} Brascamp-Lieb datum $(\mathbf{C},p)$ with $\frac12<p_i<1$ for any $1 \le i \le m$.

For every extremizable datum, the first author recently proved in \cite[Theorem~1.1]{Stability_Extremizable_BL} that the deficit controls the squared Hellinger distance to the full family of normalized extremizers, including those with non-Gaussian factors. As a consequence, an extremizable datum is Gaussian-stable if and only if all its normalized extremizers are Gaussian \cite[Corollary~1.2]{Stability_Extremizable_BL}.
This resolved partly \cite[Question 10.2]{Bennett_Tao}, giving an equivalent criterion to Gaussian stability among extremizable Brascamp-Lieb datum. Our goal here is to solve this question in the non-extremizable case.

We set $\mathcal G_1(H_i)$ the class of all normalized non-degenerate Gaussian densities on $H_i$, and we denote by $\gamma_{\Sigma,\mu}$ the Gaussian density with mean $\mu$ and covariance $\Sigma$, \textit{i.e.} $$\gamma_{\Sigma,\mu}=\frac1{\sqrt{\det(2\pi \Sigma)}}e^{-\frac12 \langle \Sigma^{-1}(x-\mu),x-\mu\rangle}.$$ 
For tuples of probability densities $f=(f_i)_{i=1}^m$ and $g=(g_i)_{i=1}^m$, we set
$$
    \delta_{\mathbf C}(f)
    =1-\frac{1}{\mathrm{BL}(\mathbf C,p)}
       \int_H \prod_{i=1}^m f_i(C_i x)^{p_i}\,dx,
    \qquad
    D_p(f,g)^2=\frac12\sum_{i=1}^m p_i
        \bigl\|\sqrt{f_i}-\sqrt{g_i}\bigr\|_{L^2(H_i)}^2.
$$
We call $g$ a \emph{compatible Gaussian tuple} if $g_i=\gamma_{\Sigma_i,C_i a}$ for some $a\in H$ and positive definite covariances $\Sigma_i$ on $H_i$.
Our main result may be summarized as follows.

\begin{theorem} \label{Equiv_Criterion_GaussianStab}
    Let $(\mathbf{C},p)$ be a Brascamp-Lieb datum with $\mathrm{BL}(\mathbf{C},p)<+\infty$. Then, the following are equivalent: 
    \begin{itemize}
        \item[(i)] There are no nested critical subspaces $U \subsetneq V$ with $\dim(V)-\dim(U)=1.$
        \item[(ii)] The datum is Gaussian-stable (see \cref{Gaussian_Stable_def}), \textit{i.e.} every normalized extremizing sequence is componentwise $L^1$-close to normalized Gaussian densities. 
        \item[(iii)] There exists $C=C(\mathbf{C},p)>0$ such that, for any probability tuple $f=(f_i)_{1 \le i \le m}$,
         \begin{equation}\label{eq:stability}
        \inf_{g\,\text{compatible Gaussian tuple}} \left( D_p(f,g)^2+\delta_{\mathbf C}(g)\right)\le C\,\delta_{\mathbf C}(f). \end{equation}
    \end{itemize}
\end{theorem}

\begin{remark}
The equivalence between (i) and (ii) provides the necessary and sufficient condition for Gaussian stability of a Brascamp-Lieb datum $(\mathbf{C},p)$ admitting a finite Brascamp-Lieb constant and thus settles \cite[Question 10.2]{Bennett_Tao}. \Cref{ex:unattained-gaussian-stability} gives a datum on $\mathbb{R}^4$ for which \eqref{eq:stability} holds although the sharp constant is unattained.

By homogeneity, \eqref{eq:stability} applies to arbitrary nonnegative $f$ of positive finite mass upon replacing each $f_i$ by $f_i/\|f_i\|_{L^1}$.  
\end{remark}

\subsection{A general strategy for stability without extremizers}
 Stability without
attainment was previously established for Hardy inequalities in
\cite{Cianchi_Ferone} through comparison with virtual extremals (see also
\cite{Ruzhansky_Suragan} for Hardy inequalities on homogeneous groups).
For Young's convolution inequality on the Heisenberg group, near-extremizers
were characterized in \cite{Christ_Heisenberg}, and a sharp square-root rate
of Gaussian approximation was obtained (for a suitable range of exponents) in \cite{ONeill_Heisenberg}. For a restricted class of Brascamp-Lieb
inequalities, componentwise Gaussian approximation was established in
\cite{Bennett_Christ} by combining Fourier invariance of Brascamp-Lieb
constants \cite{Bennett_Bez_NonlinearBL} with the sharpened Hausdorff-Young
inequality \cite{Christ_HausdorffYoung}. Our approach instead uses geometric
normalization and compactness to approximate each near-extremizer of a
Gaussian-stable datum by a compatible Gaussian tuple whose Hellinger
distance from the near-extremizer is controlled at the sharp square-root
rate and whose own deficit is bounded by a constant times the original
deficit, even when equality is unattained.

\smallskip

Let us first explain the strategy of the proof in the abstract setting
presented at the beginning of the introduction. Recall that
$\delta(u)=E(u)-\inf_X E$ and that $\mathcal P\subset X$ is the family
of comparison profiles.

We begin with the local argument. Consider a sequence $(u_k)_{k\in \mathbb N}$ with
$\delta(u_k)\to0$ and $d(u_k,\mathcal P)\to0$, and choose a nearest
profile $v_k$ for each $u_k$. Suppose that a group acts on $(X,d)$ by
isometries and that we can choose transformations $T_k$ sending $v_k$
to a fixed reference profile $v_*$. Setting $w_k=T_ku_k$ and
$\delta_k=\delta\circ T_k^{-1}$, we have
$$
    d(w_k,v_*)=d(u_k,v_k)\to0, \qquad
    \delta_k(w_k)=\delta(u_k), \qquad
    \delta_k(v_*)=\delta(v_k).
$$
In other words, the comparison profile is now fixed, and the compactness we need
concerns the transformed functionals $\delta_k$.

Suppose that the family of functionals is equipped with a topology in
which the sequence $(\delta_k)_{k\in \mathbb N}$ obtained by this normalization has a
subsequence converging to a limiting deficit $\delta_\infty$ with
$\delta_\infty(v_*)=0$. Thus $v_*$ is an optimizer for the limiting
problem, even though $\delta_k(v_*)$ may be positive for every $k$.

Assume further that a local stability estimate holds uniformly in a
neighborhood of each such limit. More precisely, if for some transformation $T$ the corresponding 
deficit $\delta_T=\delta\circ T^{-1}$ belongs to this neighborhood and
$v_*$ is a nearest profile to $w$ in $T\mathcal P$, assume that
$$
    d(w,v_*)^\alpha+\delta_T(v_*)\le C\,\delta_T(w)
    \qquad\text{whenever } d(w,v_*)\leq r,
$$
with $C$ and $r$ uniform in that neighborhood. Then, applying this estimate
to $w_k$ along the convergent subsequence and pulling it back gives
$d(u_k,v_k)^\alpha+\delta(v_k)\le C\,\delta(u_k)$ for all sufficiently
large $k$, and by the arbitrariness of the original sequence this implies the desired local estimate. 

To obtain the estimate for every $u$ of sufficiently small deficit, it
remains to show that every such $u$ lies in the neighborhood of
$\mathcal P$ where the local estimate holds. For this it suffices to show that,
for every $\eta>0$, there is a path starting at $u$ along which the
distance to $\mathcal P$ varies continuously and tends to zero, while
the deficit stays below $\delta(u)+\eta$ along the whole path. Indeed, if this holds, a path starting at
a distance greater than $r$ must reach distance $r$ where the
local estimate gives $r^\alpha\le C(\delta(u)+\eta)$, which is
impossible when $\delta(u)$ and $\eta$ are sufficiently small.

\smallskip

We now discuss how this strategy enters the proof of \cref{Equiv_Criterion_GaussianStab}. 
We first show that Gaussian stability is inherited by the data induced on critical subspaces, which implies the necessity of the non-nested criticality condition (namely condition (i) of \cref{Equiv_Criterion_GaussianStab}). Thus the main difficulty is to establish the quantitative estimate under this condition, since (iii) easily implies (ii).

For the local argument, consider an extremizing
sequence of probability tuples $(f^{(k)})_{k\in \mathbb N}$ whose distance to the compatible Gaussian
family tends to zero. First, thanks to \cref{Nearest_Compatible_Gaussian}, we choose a nearest tuple $g^{(k)}$ for each $f^{(k)}$. With the notation introduced above, the reference profile $v_*$ is the standard
Gaussian tuple $\gamma$. Also, by affine change of variables (see Step~2 of the proof of
\cref{Quantitative_Non_Extremizable_Stability}), we can send $g^{(k)}$ to $\gamma$ and
transform $\mathbf C$ into an equivalent datum $\mathbf C^{(k)}$ satisfying
$\sum_i p_i(C_i^{(k)})^*C_i^{(k)}=\mathrm{id}_H$. Since this change preserves the
Hellinger distance, the transformed tuples $w_k$ converge to $\gamma$, while the transformed deficits are $\delta_k=\delta_{\mathbf C^{(k)}}$. Thus, since 
the Brascamp-Lieb integral of $\gamma$ for $\mathbf C^{(k)}$ is one,
$$
    \delta_{\mathbf C}(g^{(k)})=\delta_{\mathbf C^{(k)}}(\gamma)
    =1-\frac{1}{\mathrm{BL}(\mathbf C^{(k)},p)},
$$
and because this deficit tends to zero (see \eqref{Telescopic_BL}), we deduce that
$\mathrm{BL}(\mathbf C^{(k)},p)\to1$.

We next show that the maps $C_i^{(k)}$ converge (up to a subsequence)
to the maps of a geometric datum with no independent line (see
\cref{Compactness_under_NoIndependence}) and the standard Gaussian tuple attains equality for this limiting datum, even
if the original datum may have no extremizers. We then exploit the spectral gap on Hermite modes
of degree at least three to obtain a uniform stability estimate (see \cref{Uniform_Local_GS}), and 
pulling this local estimate back to the original datum bounds both
$D_p(f^{(k)},g^{(k)})^2$ and $\delta_{\mathbf C}(g^{(k)})$ by a multiple of $\delta_{\mathbf C}(f^{(k)})$, proving the local result.

Finally, in this setting, the path used in the local-to-global argument is given by Gaussian
convolution: given $\eta>0$ small, choose a centered Gaussian tuple $h$ of deficit
at most $\eta$, let $h_{i,t}$ be the dilation of $h_i$ by $\sqrt t$, and consider the curve
$t\mapsto f_t=(f_i*h_{i,t})_i$ starting at $f$. Then the distance to the
compatible Gaussian family varies continuously and tends to zero as
$t\to\infty$. Also, by Ball's convolution inequality \cite[Lemma~6.1]{BCCT}, the deficit along
this path satisfies $\delta_{\mathbf C}(f_t)\le\delta_{\mathbf C}(f)+\eta$
(see \eqref{Deficit_Under_Convolution}). By the general principle described above, this proves the global stability estimate.

\subsection{Structure of the paper}

In \Cref{sec:2} we provide preliminaries on Brascamp-Lieb inequalities and structural definitions, and then show the necessity of the non-nested criticality condition for Gaussian stability. We also explain why this condition coincides with the one derived for extremizable Brascamp-Lieb data in \cite{Stability_Extremizable_BL}. Then, \Cref{sec:3} is devoted to the sharp quantitative stability. We first explain some structural properties of Brascamp-Lieb data, then establish the spectral gap needed for the proof of \cref{Quantitative_Non_Extremizable_Stability}. 

\medskip 

\noindent
\textbf{Notation.} In our estimates, we often write positive constants as $C$ and $c$, with $C$ usually denoting a constant larger than $1$ and $c$ a constant less than $1.$ The constants may vary between appearances, even within a chain of inequalities.   

\medskip 

\noindent
\textbf{AI statement.} After completing his work \cite{Stability_Extremizable_BL}, the first author used a commercial AI tool to check his paper for potential errors. The AI did not find any mistakes but noted that the paper did not fully answer the original question of Bennett and Tao, as the case of non-extremizable Brascamp–Lieb inequalities still needed to be addressed. Motivated by this observation,
the authors developed the present paper without using any AI tools.

\section{Structure of Gaussian-stable Brascamp-Lieb data}
\label{sec:2}
In this section, we first recall the main definitions of the Brascamp-Lieb theory that will be useful throughout this paper. Then, we study critical subspaces of Gaussian-stable Brascamp-Lieb data.  

\subsection{Definitions}
Let us first recall the definition of Brascamp-Lieb constant with respect to a given Brascamp-Lieb datum.

\begin{definition}
    The Brascamp-Lieb constant is defined as $$\mathrm{BL}(\mathbf{C},p)=\sup_{B_i>0}\Big\{ \frac{\prod_{i=1}^m (\det B_i)^{p_i}}{\det(\sum_{i=1}^m p_iC_i^*B_iC_i)}\Big\}^{1/2},$$ with the Brascamp-Lieb datum $$\mathbf{C}=(H,(H_i)_{1 \le i \le m},(C_i)_{1 \le i \le m}),$$ where $H,H_1,\cdots,H_m$  are Euclidean spaces and for each $i$, $C_i: H \rightarrow H_i$ is a linear surjective transformation such that $\bigcap_{j=1}^m \ker(C_j)=\{0\}$, $p=(p_i)_{1 \leq i \leq m} \subset [0;+\infty)^m.$
\end{definition}

As already evoked in the introduction, $V$ is a critical subspace of $H$ for the Brascamp-Lieb datum $(\mathbf{C},p)$ if $$\dim(V)=\sum_{i=1}^m p_i\dim(C_iV).$$ Moreover, $(\mathbf{C},p)$ is said to be simple if its only critical subspaces are the trivial ones, \textit{i.e.} $\{0\}$ and $H.$ By convention, we will often denote $$n=\dim(H), \quad n_i=\dim(H_i) \quad \forall\,1  \le i \le m.$$

For a critical subspace $V$ of a Brascamp-Lieb datum $(\mathbf{C},p)$, we may ``split'' the datum in two parts $V$ and $H/V$, which can be clearly identified with $V^\perp$, by considering its restriction and quotient. More precisely, set $$\mathbf{C}_V=(V,(C_iV)_{1 \le i \le m},(C_{i,V})_{1 \le i \le m}),$$ where $C_{i,V}=C_i|_V:V \rightarrow C_iV$ is the restriction of $C_i:H \rightarrow H_i$ and $$\mathbf{C}_{H/V}=(H/V,(H_j/C_jV)_{1 \le j \le m},(C_{j,H/V})_{1 \le j \le m}),$$ where $C_{j,H/V}: H/V \rightarrow H_j/C_jV$ is defined by setting $C_{j,H/V}(x+V)$ to be the coset $C_jx+C_jV.$
\medskip

Let us also recall the notion of equivalence between Brascamp-Lieb data. 

\begin{definition}
    Two Brascamp-Lieb data $(\mathbf{C},p)$ and $(\mathbf{C}',p')$ are equivalent if there exist invertible linear transformations $D:H' \rightarrow H$ and $D_j:H_j' \rightarrow H_j$ such that $C_j'=D_j^{-1}C_jD$ for all $1 \le j \le m$ and $p=p'.$ We refer to $D$ and $D_j$ as the intertwining transformations. Moreover, they are orthogonally equivalent if the intertwining maps are all orthogonal.
\end{definition}

The Brascamp-Lieb constant of two equivalent Brascamp-Lieb data are closely related thanks to the following lemma. 

\begin{lemma} \label{Equivalence_BL_Constants_Lemma}
    Suppose that $(\mathbf{C},p)$ and $(\mathbf{C}',p')$ are two equivalent Brascamp-Lieb data, with intertwining maps $D:H' \rightarrow H$ and $D_j:H_j' \rightarrow H_j.$ Then, $$\mathrm{BL}(\mathbf{C}',p')=\frac{\prod_{j=1}^m |\det D_j|^{p_j}}{|\det D|}\mathrm{BL}(\mathbf{C},p).$$ In particular, Brascamp-Lieb constants of orthogonally equivalent Brascamp-Lieb data coincide. 
\end{lemma}

Finally, we remind the reader of the definition of extremizable and Gaussian-extremizable Brascamp-Lieb data. 

\begin{definition}
    Let $(\mathbf{C},p)$ be a Brascamp-Lieb datum. 
    $(\mathbf{C},p)$ is extremizable if there exist functions $(g_j)_{1 \le j \le m}$, with $g_j: H_j \rightarrow [0,+\infty)$ and $0<\int_{H_j}g_j<+\infty$, so that $$\int_H \prod_{j=1}^m g_j(C_jx)^{p_j}\, dx =\mathrm{BL}(\mathbf{C},p) \prod_{j=1}^m \Big(\int_{H_j}g_j\Big)^{p_j}.$$ Moreover, $(\mathbf{C},p)$ is Gaussian-extremizable if there exist $A_j \in \mathrm{Sym}_{>0}(H_j), 1 \le j \le m$ such that $$\mathrm{BL}(\mathbf{C},p)=\bigg(\frac{\prod_{j=1}^m (\det A_j)^{p_j}}{\det \big(\sum_{j=1}^m p_jC_j^*A_jC_j\big)} \bigg)^{1/2}.$$
\end{definition}

In fact, by \cite[Proposition 6.5]{BCCT}, extremizable Brascamp-Lieb data are Gaussian-extremizable and therefore, by \cite[Proposition 3.6]{BCCT}, equivalent to a geometric Brascamp-Lieb datum, \textit{i.e.} $$\sum_{j=1}^m p_j C_j^*C_j=\mathrm{id}_H, \quad C_iC_i^*=\mathrm{id}_{H_i} \quad \forall\, 1 \le i \le m,$$ which has Brascamp-Lieb constant $1.$ Finally, we say that a geometric Brascamp-Lieb datum $(\mathbf{C},p)$ has no independent lines if and only if $$C_i^*C_i v \in \{0,v\} \quad \forall\, 1 \le i \le m \Longrightarrow v=0.$$ Furthermore, the independent subspaces are defined as the non-zero subspaces of $H$ of the form $$\bigcap_{i \in I}H_i \cap \bigcap_{i \in I^c}H_i^\perp,$$ identifying $H_i$ as subspaces of $H$, thanks to the fact that $C_i^*C_i$ is a projection for any $1 \le i \le m$. We may always assume such an identification when working with geometric Brascamp-Lieb data.

Having introduced all the necessary definitions from structural Brascamp-Lieb theory, we now turn to the notions pertaining to stability. 

\begin{definition}[Definition 7.1 in \cite{Bennett_Tao}] \label{Gaussian_Stable_def}
    The Brascamp-Lieb datum $(\mathbf{C},p)$ is Gaussian-stable if $\mathrm{BL}(\mathbf{C},p)<+\infty$ and whenever $f_i:\mathbb{R}^{n_i} \rightarrow [0;+\infty)$ are integrable with $0<\int f_i<+\infty$, such that $$\int_{\mathbb{R}^n}\prod_{i=1}^m f_i(C_ix)^{p_i}\, dx \ge (1-\epsilon)\mathrm{BL}(\mathbf{C},p)\prod_{i=1}^m \Big(\int_{\mathbb{R}^{n_i}}f_i\Big)^{p_i},$$ for some $\epsilon>0$, then there exists (uncentered) Gaussians $ \tilde g_i:\mathbb{R}^{n_i} \rightarrow [0;+\infty)$ such that $$\|f_i-\tilde g_i\|_{L^1} \le o(\|f_i\|_{L^1}) \quad \text{ for any } 1 \le i \le m,$$ where $o(X)$ denotes a quantity bounded in magnitude by $c(\epsilon)X$ for some function $c(\epsilon)$, depending on the Brascamp-Lieb datum, that tends to zero as $\epsilon \rightarrow 0.$  
\end{definition}

We introduce a definition for Brascamp-Lieb data satisfying the criterion (i) in \cref{Equiv_Criterion_GaussianStab}. 

\begin{definition}
    The Brascamp-Lieb datum $(\mathbf{C},p)$ is (GS) if $\mathrm{BL}(\mathbf{C},p)<+\infty$ and there are no nested critical subspaces $U \subsetneq V$ with $\dim(V)-\dim(U)=1.$
\end{definition}

\subsection{The one-dimensional obstruction}

In this subsection, we first prove that under extremizability, the Brascamp-Lieb datum being (GS) is equivalent to the criterion of Gaussian stability obtained in \cite{Stability_Extremizable_BL}. Then, we prove the implication (ii) to (i) in \cref{Equiv_Criterion_GaussianStab}. 
Finally, we give an explicit non-extremizable example of Brascamp-Lieb datum, that is nonetheless Gaussian-stable by \cref{Equiv_Criterion_GaussianStab}.

The following proposition proves the equivalence of a Brascamp-Lieb datum being (GS) and its absence of non-zero independent subspaces after geometric normalization, that was highlighted as the correct criterion for Gaussian stability among Gaussian-extremizable data in \cite[Corollary 1.2]{Stability_Extremizable_BL}. 

\begin{proposition} \label{NoNested_Equiv_NoIndependence_Geo}
Let $(\mathbf{C},p)$ a Gaussian-extremizable Brascamp-Lieb datum. 
    The following are equivalent:
    \begin{itemize}
    \item[(i)] If $(\mathbf{C}',p)$ is a geometric Brascamp-Lieb datum that is equivalent to $(\mathbf{C},p)$, it has no non-zero independent subspaces or equivalently, no independent lines. 
        \item[(ii)] There are no critical subspaces of dimension $1.$
        \item[(iii)] There are no nested critical subspaces $U \subsetneq V$ with $\dim(V)-\dim(U)=1.$
    \end{itemize}
\end{proposition}

\begin{proof}
    We can assume that $(\mathbf{C},p)$ is a geometric Brascamp-Lieb datum. 
    If not, it suffices to notice that criticality and dimensions are preserved by the change of variables $$C_i'=D_i^{-1}C_iD,$$ where $D: H'\rightarrow H$ and $D_i:H_i' \rightarrow H_i$ are linear invertible transformations, since $C_i'(D^{-1}V)=D_i^{-1}(C_iV)$ and $$\dim_{H'}(D^{-1}V)=\dim_{H}(V), \quad \dim_{H_i'}( C_i'(D^{-1}V))=\dim_{H_i}(C_iV),$$ for any $1 \le i \le m$ and for any subspace $V \subset H.$

    Since $C_i: H \rightarrow H_i$ are projections, it may be assumed that $H_i \subset H.$ The next claim is well-known to experts but for completeness, we include a brief proof.
    \begin{lemma} \label{Commuting_Proj_Equiv_Critical}
        Let $(\mathbf{C},p)$ a geometric datum. Then, $W \subset H$ is critical if and only if $C_i^*C_iW \subset W$ for any $1 \le i \le m.$
    \end{lemma}

    \begin{proof}
    Let $P_W$ denote the orthogonal projection onto $W.$ Then, \begin{equation} \label{Dimension_Eq_Prop} \dim(W)=\sum_{i=1}^m p_i \mathrm{Tr}(C_i^*C_iP_W)=\sum_{i=1}^m p_i \|C_i^*C_i|_W\|_{\mathrm{HS}}^2.\end{equation} Since $C_i^*C_i|_W$ is a contraction, $$\|C_i^*C_i|_W\|_{\mathrm{HS}}^2 \le \mathrm{rk}(C_i^*C_i|_W)= \dim(C_i^*C_iW).$$
    If $W$ is critical, $$\dim_H(W)=\sum_{i=1}^m p_i \dim_{H_i}(C_iW)=\sum_{i=1}^m p_i\dim_H(C_i^*C_iW),$$ which implies, as $p_i>0$ for any $1 \le i \le m$, that $$\|C_i^*C_i|_W\|_{\mathrm{HS}}^2=\dim(C_i^*C_iW) \text{ for any } 1 \le i \le m,$$ so that every non-zero singular value of $C_i^*C_i|_W$ equals one. For any $x \in H$, $$\|C_i^*C_ix\|=\|x\| \Longrightarrow C_i^*C_ix=x,$$ by properties of projections. Applying this to the singular vectors of $C_i^*C_i|_W$ associated to the singular value $1$ shows that $$W=(W \cap H_i)\oplus (W \cap H_i^\perp),$$ and in particular, $C_i^*C_iW \subset W.$ Conversely, if $W$ is invariant under $C_i^*C_i$ for any $1 \le i \le m$, $$C_i^*C_i|_W \text{ is an orthogonal projection onto } C_i^*C_iW,$$ which implies that $\mathrm{Tr}(C_i^*C_iP_W)=\dim_H(C_i^*C_iW)=\dim_{H_i}(C_iW)$ and proves the criticality of $W$ by \cref{Dimension_Eq_Prop}. 
    \end{proof}
    \hfill \\
     (ii) $\Longrightarrow$ (iii): Assume that $U \subsetneq V$ are critical and $$\dim(V)-\dim(U)=1.$$ Define $L=V \cap U^\perp$, which implies that $$V=U \oplus L, \quad  \dim(L)=1.$$ By \cref{Commuting_Proj_Equiv_Critical}, both $U$ and $V$ are invariant under $C_i^*C_i$ for all $1 \le i \le m$ and by self-adjointness, $U^\perp$ is also invariant under $C_i^*C_i$ for any $1 \le i \le m.$ Thus, $$C_i^*C_iL \subset C_i^*C_iV \cap C_i^*C_i(U^\perp) \subset L \quad \forall\, 1 \le i \le m,$$ which proves again using \cref{Commuting_Proj_Equiv_Critical} that $L$ is a one-dimensional critical subspace. 
    \hfill \\
    (i) $\Longrightarrow$ (ii): Consider $L$ a critical subspace of dimension $1$ and $v \in L, v \ne 0.$ Then, $$C_i^*C_iv=\lambda_i v \text{ for some } \lambda_i \in \mathbb{R},$$ but as $C_i^*C_i$ is a projection onto $H_i$, $\lambda_i \in \{0,1\}$ for any $1 \le i \le m.$ 
    \hfill \\
    In other words, $$C_i^*C_iv \in \{0,v\} \quad \forall\, 1 \le i \le m,$$ and this means considering $J=\{ 1 \le i \le m: C_i^*C_iv=v\}$ that $$0 \ne v \in \bigcap_{j \in J}H_j \cap \bigcap_{i \in J^c}H_i^\perp.$$ Hence, $(\mathbf{C},p)$ has a non-zero independent subspace. 
    \hfill \\
   (iii) $\Longrightarrow$ (i): If $(\mathbf{C},p)$ has a non-zero independent subspace, we consider $v$ a non-zero element of it. Then, $$C_i^*C_iv \in \{0,v\} \quad \forall\, 1 \le i \le m,$$ so that the line $L=\mathbb{R}v$ is invariant under $C_i^*C_i$ for all $1 \le i \le m.$ By the previous claim, this shows that $L$ is critical and we set $U=\{0\}, V=L$ that are nested critical subspaces with dimension difference one.  
\end{proof}

We now move on to the proof of the implication (ii) to (i) in \cref{Equiv_Criterion_GaussianStab}. In the next lemma, we recall \cite[Lemma 4.8]{BCCT}, which shows that Brascamp-Lieb constants split along critical subspaces, and additionally prove that Gaussian stability also retains this splitting property.

\begin{lemma} \label{Stability_inherited_critical}
    Assume that $(\mathbf{C},p)$ is a Brascamp-Lieb datum with finite constant and $V \subset H$ a critical subspace. Then, $$\mathrm{BL}(\mathbf{C},p)=\mathrm{BL}(\mathbf{C}_V,p) \cdot \mathrm{BL}(\mathbf{C}_{H/V},p),$$ and Gaussian stability of $(\mathbf{C},p)$ implies Gaussian stability of $(\mathbf{C}_V,p)$ and $(\mathbf{C}_{H/V},p).$
\end{lemma}

\begin{proof}
    As explained previously, the multiplicative property is a consequence of \cite[Lemma 4.8]{BCCT}, with the submultiplicativity (\textit{i.e.} $\le$) of the Brascamp-Lieb constant being an easy consequence of Fubini (see \cite[Lemma 4.7]{BCCT}). It is nonetheless worth revisiting the way used by Bennett-Carbery-Christ-Tao of proving the more difficult inequality (\textit{i.e.} $\ge$) to show that Gaussian stability transfers to critical subspaces. More precisely, set $$0<C_V<\mathrm{BL}(\mathbf{C}_V,p), \quad 0<C_{H/V}< \mathrm{BL}(\mathbf{C}_{H/V},p),$$ and normalized inputs $(f_{j,V})_{1 \le j \le m}, (f_{j,H/V})_{1 \le j \le m},$ such that $$\int_V \prod_{j=1}^m f_{j,V}(C_{j,V}x)^{p_j}\, dx \ge C_V, \quad \int_{H/V} \prod_{j=1}^m f_{j,H/V}(C_{j,H/V}x)^{p_j}\, dx \ge C_{H/V}.$$ 
    Set $\lambda>1$ and define $$f_j^{(\lambda)}(v_j+w_j)=\lambda^{n_j-\dim(C_jV)}f_{j,V}(v_j)f_{j,H/V}(\lambda w_j) \quad \forall\, v_j \in C_jV, w_j \in (C_jV)^\perp,$$ identifying $H_j/(C_jV)$ with $(C_jV)^\perp$ in the usual way. By Fubini-Tonelli, $$\int_{H_j}f_j^{(\lambda)}=1.$$ Then, $$\prod_{j=1}^m f_j^{(\lambda)}(C_j(v+\lambda^{-1}w))^{p_j}=\lambda^{n-\dim V}\prod_{j=1}^m f_{j,V}(C_{j,V}v+\lambda^{-1}\pi_{C_jV}(C_jw))^{p_j} f_{j,H/V}(C_{j,H/V}w)^{p_j}, $$ so that $$\int_H \prod_{j=1}^m (f_j^{(\lambda)} \circ C_j)^{p_j}=\int_{V^\perp}\int_V \prod_{j=1}^m f_{j,V}(C_{j,V}v+\lambda^{-1}\pi_{C_jV}(C_jw))^{p_j} \, \prod_{j=1}^m f_{j,H/V}(C_{j,H/V}w)^{p_j}\, dv\,  dw.$$
    If we define $$F_t(w)=\int_V \prod_{j=1}^m f_{j,V}(C_{j,V}v+t\pi_{C_jV}(C_jw))^{p_j}\, dv,$$ by applying the Brascamp-Lieb inequality corresponding to the datum $(\mathbf{C}_V,p)$ and $|u^p-v^p| \le |u-v|^p$, $$\begin{array}{lll}
    \big|F_t(w)-F_0(w)\big| &\le& \ds \sum_{i=1}^m \Big| \int_V \prod_{j<i}f_{j,V}(C_{j,V}v+t\pi_{C_jV}(C_jw))^{p_j} \\
    \nm 
    && \qquad \ds \big[f_{i,V}(C_{i,V}v+t\pi_{C_iV}(C_iw))^{p_i}-f_{i,V}(C_{i,V}v)^{p_i}\big]\prod_{j>i}f_{j,V}(C_jv)^{p_j}\, dv \Big|    \\
    \nm
    &\le& \ds  \mathrm{BL}(\mathbf{C}_V,p)\sum_{i=1}^m \|f_{i,V}(\cdot+t\pi_{C_iV}(C_iw))-f_{i,V}\|_{L^1}^{p_i} \rightarrow_{t \rightarrow 0}0.
    \end{array}$$ Moreover, note that $$0 \le F_t(w) \le \mathrm{BL}(\mathbf{C}_V,p).$$
    Taking limits as $\lambda \rightarrow +\infty$ gives by dominated convergence that $$\int_H \prod_{j=1}^m (f_j^{(\lambda)} \circ C_j)^{p_j} \rightarrow_{\lambda \rightarrow +\infty} \int_{V^\perp} \Big(\int_V \prod_{j=1}^m f_{j,V}(C_{j,V}v)^{p_j}\, dv\Big) \prod_{j=1}^m f_{j,H/V}(C_{j,H/V}w)^{p_j}\, dw \ge C_VC_{H/V}.$$ 
    Now, assume that $(\mathbf{C},p)$ is Gaussian stable. We consider a normalized input $(f_{j,V})_{1 \le j \le m}$ with $C_V=\mathrm{BL}(\mathbf{C}_V,p)(1-\frac\epsilon 4)$, together with a normalized near-optimizer for $\mathrm{BL}(\mathbf{C}_{H/V},p)$ with $C_{H/V}=\mathrm{BL}(\mathbf{C}_{H/V},p)(1-\frac \epsilon 4)$, so that $$\int_H \prod_{j=1}^m (f_j^{(\lambda)} \circ C_j)^{p_j} \ge  C_VC_{H/V}-\frac \epsilon2 \mathrm{BL}(\mathbf{C},p) \ge (1-\epsilon)\mathrm{BL}(\mathbf{C},p),$$ for $\lambda>1$ large enough. 
    Using the Gaussian stability of $(\mathbf{C},p)$ and the fact that 
    $$\inf_{g_i \in \mathcal G_1(H_i)}\|f_i^{(\lambda)}-g_i\|_{L^1} \ge \inf_{g_{i,V} \in \mathcal G_1(C_iV)}\|f_{i,V}-g_{i,V}\|_{L^1},$$ as the marginal of $f_j^{(\lambda)}$ on $C_jV$ is $f_{j,V}$ and taking marginals contracts the $L^1$ distance, proves that $(\mathbf{C}_V,p)$ is Gaussian stable. The same arguments prove that $(\mathbf{C}_{H/V},p)$ is also Gaussian stable.
\end{proof}

\begin{proposition} \label{Intermediate_Implication_GaussianStab}
    If $(\mathbf{C},p)$ is a Gaussian-stable Brascamp-Lieb datum, it has no nested critical subspaces $U \subsetneq V$ with $\dim(V)-\dim(U)=1.$
\end{proposition}

\begin{proof}
Assume that $(\mathbf{C},p)$ a Gaussian-stable Brascamp-Lieb datum.
We prove the proposition by contradiction, \textit{i.e.} suppose that $U \subsetneq V$ are both critical subspaces with $$\dim(V)-\dim(U)=\dim(V/U)=1.$$
    By \cref{Stability_inherited_critical}, Gaussian stability first passes to its restriction to $V$, namely the datum $(\mathbf{C}_V,p)$, and then to its quotient by $U$, namely the datum $(\mathbf{C}_{V/U},p).$
    In a one-dimensional finite datum, each non-zero target is one-dimensional and each non-zero map is of the form $t \mapsto a_it$ for $a_i \ne 0$. Moreover, by finiteness, the scaling condition gives $$\sum_{i: a_i \ne 0}p_i=1.$$ In other words, considering $I=\{ 1 \le i \le m: a_i \ne 0\}$, the Brascamp-Lieb inequality corresponding to the datum $(\mathbf{C}_{V/U},p)$ is $$\int_{\mathbb{R}}\prod_{i \in I}f_i(a_it)^{p_i}\, dt \le \prod_{i \in I}|a_i|^{-p_i}\cdot \prod_{i \in I}\Big(\int_{\mathbb{R}}f_i\Big)^{p_i}.$$ This is exactly the sharp H\"older's inequality, with $$f_i=|a_i|^{-1}h(s/a_i),$$ for any positive function $h$, as extremizers of this inequality. In particular, $(\mathbf{C}_{V/U},p)$ is not Gaussian-stable, which contradicts the original assumption of Gaussian stability of $(\mathbf{C},p).$
\end{proof}

\begin{remark}
    If there exist nested critical subspaces $U \subsetneq V$ with $\dim(V)-\dim(U)=1$, this implies that there exists $I \subset \{1,\cdots,m\}$ such that $$\sum_{i \in I}p_i=1.$$ 
    In particular, if a finite datum satisfies $1/2<p_i<1$ for all $i$, no such subset exists and \eqref{eq:stability} holds. Recall that, for simple data in this range, qualitative stability with respect to Gaussian extremizers was proved in \cite[Theorem~1.4]{Bennett_Christ}.
\end{remark}

Let us conclude this section with an example of non-extremizable (GS) Brascamp-Lieb datum.

\begin{example}\label{ex:unattained-gaussian-stability}
    Consider $H=\mathbb{R}^4, H_i=\mathbb{R}^2, p_i=\frac12$ for $1 \le i \le 4$, and $$C_1=\begin{pmatrix}
        1 & 0 & 0 & 0 \\
        0 & 0 & 1 & 0
    \end{pmatrix}, \quad C_2=\begin{pmatrix}
        0 & 1 & 0 & 0 \\
        0 & 0 & 0 & 1
    \end{pmatrix},  \quad C_3=\begin{pmatrix}
        1 & 1 & 0 & 0 \\
        0 & 0 & 1 & 1
    \end{pmatrix} \quad  \text{and}  \quad  C_4=\begin{pmatrix}
        1 & -1 & 0 & 0 \\
        1 & 0 & 1 & -1
    \end{pmatrix}.$$ 
    Let $V=\{x_1=x_2=0\}$, which is easily seen to be a critical subspace for the datum $(\mathbf{C},p).$ Both its restriction to $V$ and to its quotient $H/V \equiv\{x_3=x_4=0\}$ give the same datum: $$C_{1,V}=\begin{pmatrix}
        1 & 0
    \end{pmatrix},\quad  C_{2,V}=\begin{pmatrix}
        0 & 1
    \end{pmatrix}, \quad  C_{3,V}=\begin{pmatrix}
        1 & 1
    \end{pmatrix},\quad  C_{4,V}=\begin{pmatrix}
        1 & -1
    \end{pmatrix}.$$ 
    Its only critical subspaces are $\{0\}$ and $\mathbb{R}^2$, since every subspace of dimension $1$ is included in the kernel of $C_{i,V}$ for at most a single $1 \le i \le 4$. Dividing $C_{3,V}$ and $C_{4,V}$ by $\sqrt 2$ provides an equivalent geometric datum, since $$\sum_{i=1}^2 p_iC_{i,V}^*C_{i,V}=\frac12I_2, \quad \sum_{i=3}^4 p_iC_{i,V}^*C_{i,V}=I_2.$$ Hence, the Brascamp-Lieb constant of $(\mathbf{C}|_V,p)$ is equal to $1/\sqrt 2$, so that by multiplicativity of Brascamp-Lieb constants, $$\mathrm{BL}(\mathbf{C},p)=\mathrm{BL}(\mathbf{C}|_V, p) \cdot \mathrm{BL}(\mathbf{C}_{H/V},p)=\frac12.$$ 
    Moreover, notice that $\ker(C_i) \cap \ker(C_j)=\{0\}$ for any $i \ne j.$ Thus, for any subspace $U$ of dimension $1$, $$\sum_{i=1}^4 p_i\dim(C_iU) \ge \frac32>1=\dim(U),$$ while for any subspace $W$ of dimension $3$, $\dim(C_iW)=1$ exactly when $W$ contains $\ker(C_i)$. It cannot contain two such kernels, as they are two-dimensional and their direct sum equals $\mathbb{R}^4.$ Therefore, $$\sum_{i=1}^4 p_i\dim(C_iW) \ge \frac12(1+2+2+2)=\frac72>3.$$ 
    In particular, all critical dimensions lie in $\{0,2,4\}$, which implies that (i) of \cref{Equiv_Criterion_GaussianStab} is satisfied.

    From \cite[Theorem 7.13]{BCCT}, in order to prove that the datum is not Gaussian extremizable, it suffices to check that $V$ can not be part of a critical pair. Recall that $(V,W)$ is said to be a critical pair for $\mathbf{C}$ if the critical subspaces $V,W$ are complementary in $H$, \textit{i.e.} $$V \cap W=\{0\}, V+W=H,$$ and for each $1 \le j \le m$, $C_jV$ and $C_jW$ are complementary in $H_j.$ 
    A complement $W$ to $V$ is a subspace of the form $$\Big\{(x_1,x_2,x_3,x_4)\in \mathbb{R}^4: x_3=ax_1+bx_2, x_4=cx_1+dx_2 \Big\}.$$ 
    If $W$ is critical, each of the subspaces $C_iW$ must have exactly dimension $1$ to be complementary to $C_iV.$ Using this condition for $i=1,2$ gives that $b=c=0$, since $$C_1W=\{(x_1,ax_1+bx_2): x_1,x_2 \in \mathbb{R}\}, \quad C_2W=\{(x_2,cx_1+dx_2): x_1,x_2 \in \mathbb{R}\}.$$ Then, $$C_3W=\{ (x_1+x_2,ax_1+dx_2): x_1,x_2 \in \mathbb{R}\},$$ so that the condition for $i=3$ forces $a=d$, while $$C_4W=\{(x_1-x_2,(1+a)x_1-dx_2): x_1,x_2 \in \mathbb{R}\},$$ so that the condition for $i=4$ forces $1+a=d.$ This proves the desired claim. 
\end{example}

\section{Hellinger stability of (GS) Brascamp-Lieb data}
\label{sec:3}

The main goal of this section is to prove the implication (i) to (iii) of \cref{Equiv_Criterion_GaussianStab}. 
In fact, the proof strategy is as follows: we first show some compactness properties about (GS) Brascamp-Lieb data by comparing them with (GS) geometric data and then revisit the proof of the main result of \cite{Stability_Extremizable_BL} to improve it to a \textit{uniform} local argument.

\subsection{Compactness of normalized data}

In this subsection, we prove structural facts, that aim at achieving a better understanding of general Brascamp-Lieb data; especially, including those not being necessarily extremizable. 

\begin{lemma} \label{Datum_Stability}
    Suppose that $(\mathbf{C},p)$ is a Brascamp-Lieb datum with finite Brascamp-Lieb constant. Assume further that \begin{equation} \label{Source_Normalization}\sum_{i=1}^m p_iC_i^*C_i=\mathrm{id}_H.\end{equation} Then, $\mathrm{BL}(\mathbf{C},p) \ge 1$ and $$\|C_iC_i^*-\mathrm{id}_{H_i}\|_{\mathrm{HS}}^2 \le c_i \log \mathrm{BL}(\mathbf{C},p),$$ where $c_i$ only depends on the exponent $p_i.$
\end{lemma}

\begin{remark} \label{Limit_Source_Normalized=Geometric}
     In particular, if $(\mathbf{C}^{(k)},p)$ satisfy \cref{Source_Normalization} and $\mathrm{BL}(\mathbf{C}^{(k)},p)\rightarrow_{k \rightarrow +\infty}1$, then at least one convergent subsequence exists and every limit obtained from a convergent subsequence is a geometric datum. Indeed, this is a direct consequence of compactness, as by \cref{Source_Normalization}, $$p_i(C_i^{(k)})^* C_i^{(k)} \le \mathrm{id}_H \Longrightarrow \|C_i^{(k)}\|_{\mathrm{op}} \le p_i^{-1/2},$$ and of \cref{Datum_Stability}.  
\end{remark}

\begin{proof}
    Considering the Gaussian tuple $(\mathrm{id}_{H_i})_{1 \le i \le m}$ immediately implies that $\mathrm{BL}(\mathbf{C},p) \ge 1.$  By \cref{Source_Normalization}, $$C_i^*C_i \le p_i^{-1}\mathrm{id}_H \Longrightarrow C_iC_i^* \le p_i^{-1}\mathrm{id}_{H_i},$$ for any $1 \le i \le m.$ Fix $1 \le j \le m$ and set $X=\mathrm{id}_{H_j}-C_jC_j^*.$ Define $$
    l_j(t)= \ds \log \Bigg( \frac{\prod_{i \ne  j} \det(\mathrm{id}_{H_i})^{p_i/2} \cdot \det(e^{tX})^{p_j/2}}{\det(\sum_{i \ne j} p_i C_i^*C_i+p_jC_j^* e^{tX}C_j)^{1/2}} \Bigg)= \frac12 \big[p_j t \mathrm{Tr}(X)-\log \det(R_j(t))\big],
    $$ where $$R_j(t)=\mathrm{id}_H+p_jC_j^*(e^{tX}-\mathrm{id}_{H_j})C_j.$$ 
    Then, $l_j(0)=0$ and $$l_j'(0)=\frac {p_j}2 \mathrm{Tr}\Big( (\mathrm{id}_{H_j}-C_jC_j^*)X\Big)=\frac{p_j}2\|X\|_{\mathrm{HS}}^2.$$ Moreover, denoting $L_j=1+p_j^{-1}$, $$\|X\|_{\mathrm{op}} \le L_j \Longrightarrow e^{-L_j}\mathrm{id}_H \le \mathrm{id}_H+p_jC_j^*(e^{tX}-\mathrm{id}_{H_j})C_j \le e^{L_j} \mathrm{id}_H \quad \forall\, |t| \le 1.$$ In addition, $$\frac {d^k}{dt^k}\Big[ \mathrm{id}_H+p_j C_j^*(e^{tX}-\mathrm{id}_{H_j})C_j \Big]=p_jC_j^*e^{tX}X^kC_j.$$ Using $p_j\|C_j\|_{\mathrm{op}}^2 \le 1$, $$\big|\mathrm{Tr}(R_j^{-1}R_j'')\big| \le e^{2L_j}\|X\|_{\mathrm{HS}}^2 \text{ and } \big|\mathrm{Tr}\big((R_j^{-1}R_j')^2\big)\big| \le e^{4L_j}\|X\|_{\mathrm{HS}}^2.$$ Hence, $$|l_j''(t)|=\Big|\frac12 \Big(\mathrm{Tr}\big((R_j^{-1}(t)R_j'(t))^2\big)-\mathrm{Tr}\big(R_j^{-1}(t)R_j''(t)\big)\Big)\Big| \le \frac{e^{2L_j}+e^{4L_j}}2 \|X\|_{\mathrm{HS}}^2 \quad \forall\, |t| \le 1.$$ Therefore, considering $t_j=\min\{1,p_j/(e^{2L_j}+e^{4L_j})\}$, one has by Taylor's formula that $$\log \mathrm{BL}(\mathbf{C},p) \ge l_j(t_j)=l_j(0)+t_jl_j'(0)+ \int_0^{t_j}(t_j-t)\cdot l_j''(t)\, dt\ge  \frac{p_jt_j}{4}\|X\|_{\mathrm{HS}}^2.$$
\end{proof}

Under simplicity of a geometric datum $(\mathbf{C}',p)$, we prove that limits of equivalent data satisfying the normalization \cref{Source_Normalization} are orthogonally equivalent to $(\mathbf{C}',p).$

\begin{lemma} \label{Limit_SimpleDatum}
    Let $(\mathbf{C}',p)$ a simple geometric datum. Then, every limit of data of the form $$C_i^{(k)}=D_i^{(k)}C_i'(D^{(k)})^{-1} \text{ satisfying } \sum_{i=1}^m p_i(C_i^{(k)})^* C_i^{(k)}=\mathrm{id}_H, \quad \mathrm{BL}(\mathbf{C}^{(k)},p) \rightarrow_{k \rightarrow +\infty}1,$$ is orthogonally equivalent to $(\mathbf{C}',p)$.
\end{lemma}

\begin{proof}
    For positive definite matrices $A_i \in \mathrm{Sym}_{>0}(H_i)$, define $$F((A_i)_{1 \le i \le m}):=\log \det\Big(\sum_{i=1}^m p_i(C_i')^* A_iC_i'\Big)-\sum_{i=1}^m p_i \log \det(A_i).$$ As $(\mathbf{C}',p)$ is geometric, $F \ge F((\mathrm{id}_{H_i})_{1 \le i \le m})=0.$ From \cite[Lemma 2.9]{Stability_Extremizable_BL} and the fact that $(\mathbf{C}',p)$ is simple, we get that \begin{equation} \label{Linear/Quadratic_Growth} F((e^{X_i})_{1 \le i \le m}) \ge c\min\{\|X\|_p, \|X\|_p^2\}, \quad \forall\,  X:=(X_i)_{1 \le i \le m} \text{ such that } \langle X,\mathrm{id}_{\oplus_{i=1}^m H_i}\rangle_p=0.\end{equation} 
    Here, recall that $$\|X\|_p^2=\sum_{i=1}^m p_i\|X_i\|_{\mathrm{HS}}^2,$$ and more generally, $$\langle X,Y\rangle_p=\sum_{i=1}^m p_i \mathrm{Tr}(X_iY_i) \quad \forall\, X,Y \in \{X_1 \oplus \cdots \oplus X_m: X_i \in \mathrm{Sym}(H_i)\}.$$
    Define $A_i^{(k)}=(D_i^{(k)})^*D_i^{(k)}.$ Then, \begin{equation} \label{Equivalence_Lemma3.3} \sum_{i=1}^m p_i (C_i')^* A_i^{(k)}C_i'=\sum_{i=1}^m p_i (D_i^{(k)}C_i')^* D_i^{(k)}C_i'=(D^{(k)})^*D^{(k)},\end{equation} and consequently, $$F((A_i^{(k)})_{1 \le i \le m})=\log \Bigg(\frac{|\det D^{(k)}|^2}{\prod_{i=1}^m |\det D_i^{(k)}|^{2p_i}}\Bigg)=2 \log \mathrm{BL}(\mathbf{C}^{(k)},p) \rightarrow_{k \rightarrow +\infty}0,$$ using \cref{Equivalence_BL_Constants_Lemma} for the second equality. Defining $$\hat{A}_i^{(k)}=\Big(\prod_{j=1}^m \det(A_j^{(k)})^{p_j}\Big)^{-1/n}A_i^{(k)}=e^{\hat X_i^{(k)}}, \quad  \hat{X}_i^{(k)}=\log A_i^{(k)}-\Big(\frac1n \sum_{j=1}^m p_j \mathrm{Tr}(\log A_j^{(k)})\Big)\mathrm{id}_{H_i},$$ we have that $$F((A_i^{(k)})_{1 \le i \le m})=F((\hat{A}_i^{(k)})_{1 \le i \le m})=F((e^{\hat{X}_i^{(k)}})_{1 \le i \le m}),$$ and $$\sum_{i=1}^m p_i \mathrm{Tr}(\hat{X}_i^{(k)})=0.$$ Hence, by \cref{Linear/Quadratic_Growth}, $\|\hat{X}_i^{(k)}\|_p \rightarrow_{k \rightarrow +\infty} 0$ and so, $\hat{A}_i^{(k)} \rightarrow_{k \rightarrow +\infty} \mathrm{id}_{H_i}.$ We then set $$\hat{D}_i^{(k)}=\Big(\prod_{j=1}^m \det(A_j^{(k)})^{p_j}\Big)^{-1/2n}D_i^{(k)}, \quad \hat{D}^{(k)}=\Big(\prod_{j=1}^m \det(A_j^{(k)})^{p_j}\Big)^{-1/2n}D^{(k)}. $$ Consequently, using the definitions and by \cref{Equivalence_Lemma3.3}, $$C_i^{(k)}=\hat{D}_i^{(k)}C_i'(\hat{D}^{(k)})^{-1}, \quad (\hat{D}^{(k)})^* \hat D^{(k)}=\sum_{i=1}^m p_i(C_i')^*\hat A_i^{(k)}C_i' \rightarrow_{k \rightarrow +\infty} \sum_{i=1}^m p_i(C_i')^*C_i'=\mathrm{id}_H,$$ and $$(\hat{D}_i^{(k)})^*\hat{D}_i^{(k)}=\hat A_i^{(k)} \rightarrow_{k \rightarrow +\infty}\mathrm{id}_{H_i}.$$
    Using polar decomposition, the intertwining maps $\hat{D}_i^{(k)}$ and $\hat{D}^{(k)}$ have simultaneously convergent subsequences whose limits are orthogonal. 
\end{proof}

Finally, we show the absence of independent lines in limits of sequences of Brascamp-Lieb datum, which satisfy the following conditions: \cref{Source_Normalization}, being equivalent to a (GS) Brascamp-Lieb datum and having Brascamp-Lieb constants converging to $1.$

\begin{proposition} \label{Compactness_under_NoIndependence}
    Assume that $(\mathbf{C}',p)$ is a (GS) Brascamp-Lieb datum. Let $(\mathbf{C}^{(k)},p)$ such that $$C_i^{(k)}=D_i^{(k)}C_i'(D^{(k)})^{-1} \text{ satisfying } \sum_{i=1}^m p_i(C_i^{(k)})^* C_i^{(k)}=\mathrm{id}_H, \quad \mathrm{BL}(\mathbf{C}^{(k)},p) \rightarrow_{k \rightarrow +\infty}1.$$ Then, every limit $(\mathbf{C},p)$ of such data is geometric and there is no $v \ne 0$ such that $C_i^*C_iv \in \{0,v\}$ for any $1 \le i \le m$ (\textit{i.e.} has no independent lines).  
\end{proposition}

\begin{proof}
    The limits of such data being geometric is a consequence of \cref{Limit_Source_Normalized=Geometric}. We prove the remaining assertion by induction on the dimension of $H.$

    First, let us work under the hypothesis that $(\mathbf{C}',p)$ is simple. Then, it is Gaussian extremizable by \cite[Proposition 5.2]{BCCT}, and we may assume that it is geometric. Using \cref{Limit_SimpleDatum}, we get that every limit is orthogonally equivalent to $(\mathbf{C}',p)$ and in particular, also simple. Unless $\dim(H)=1$, which is already excluded by the assumption on $(\mathbf{C}',p)$, no independent line could exist, as this would be a non-zero proper critical subspace.

    Otherwise, we fix a non-zero proper critical subspace $V$ of $(\mathbf{C}',p)$ and $(C_i)_{1 \le i \le m}$ a limit of $(C_i^{(k)})_{1 \le i \le m}$. Here, we relabeled the subsequence converging to $(\mathbf{C},p)$ by the whole sequence $(C_i^{(k)})_{k \ge 1}$ for any $1 \le i \le m.$ Set $V_k=D^{(k)}V$ and $U_{i,k}=D_i^{(k)}C_i'V=C_i^{(k)}V_k.$ Up to subsequences, the compactness of Grassmanian spaces, \textit{i.e.} the set of all $d$-dimensional subspaces of $H$, gives $V_k \rightarrow E$ and $U_{i,k} \rightarrow F_i$, with the same dimensions. Then, $C_iE \subset F_i$ and as $(\mathbf{C},p)$ is geometric, \cref{Dimension_Eq_Prop} gives  $$\begin{array}{lll}
    \ds \dim(E) &=& \ds \sum_{i=1}^m p_i \|C_i^*C_i|_E\|_{\mathrm{HS}}^2 \le \sum_{i=1}^m p_i \dim(C_iE) \le \sum_{i=1}^m p_i\dim(F_i) \\
    \nm
    &\le& \ds \sum_{i=1}^m p_i\dim(U_{i,k})=\sum_{i=1}^m p_i\dim(C_i'V)=\dim(V)=\dim(E),
    \end{array}$$ where we also used that $D_i^{(k)},D^{(k)}$ are linear invertible maps and that $V$ is a critical subspace of $(\mathbf{C}',p).$
    
    This implies that all inequalities are equalities, and in particular, $C_iE=F_i$ and $C_i^*C_iE \subset E$ for any $1 \le i \le m$, as $E$ must be critical for $(\mathbf{C},p).$ Choosing convergent orthonormal adapted coordinates, $$C_i^{(k)}=\begin{pmatrix}
        R_i^{(k)} & S_i^{(k)}\\
        0 & Q_i^{(k)}
    \end{pmatrix}, \quad S_i^{(k)} \rightarrow_{k \rightarrow +\infty} 0.$$ 
Then, $$\sum_{i=1}^m p_i(R_i^{(k)})^* R_i^{(k)}=\mathrm{id}_E, \quad \sum_{i=1}^m p_i(Q_i^{(k)})^*Q_i^{(k)}=\mathrm{id}_{E^\perp}-\sum_{i=1}^m p_i(S_i^{(k)})^* S_i^{(k)} \le \mathrm{id}_{E^\perp},$$ which implies that $$\mathrm{BL}(\textbf{R}^{(k)},p) \ge 1, \quad \mathrm{BL}(\textbf{Q}^{(k)},p) \ge \det\Big(\sum_{i=1}^m p_i (Q_i^{(k)})^*Q_i^{(k)}\Big)^{-1/2} \ge 1.$$ Moreover, by multiplicativity of the Brascamp-Lieb constants, $$\mathrm{BL}(\mathbf{C}^{(k)},p)=\mathrm{BL}(\textbf{R}^{(k)},p) \cdot \mathrm{BL}(\textbf{Q}^{(k)},p),$$ which implies that both $\mathrm{BL}(\textbf{R}^{(k)},p)$ and $\mathrm{BL}(\textbf{Q}^{(k)},p)$ tend to $1.$ We set $$\tilde Q_i^{(k)}=Q_i^{(k)}\Big( \sum_{i=1}^m p_i(Q_i^{(k)})^*Q_i^{(k)}\Big)^{-1/2},$$ so that $\sum_{i=1}^m p_i(\tilde Q_i^{(k)})^* \tilde Q_i^{(k)}=\mathrm{id}_{E^\perp}$ and $$1 \le \mathrm{BL}(\tilde{\textbf{Q}}^{(k)},p)=\det\Big(\sum_{i=1}^m p_i (Q_i^{(k)})^*Q_i^{(k)}\Big)^{1/2}\mathrm{BL}(\textbf{Q}^{(k)},p) \le \mathrm{BL}(\textbf{Q}^{(k)},p) \rightarrow_{k \rightarrow +\infty} 1.$$ 

Both induced $(\mathbf{C}'_V,p)$ and $(\mathbf{C}'_{H/V},p)$ satisfy the assumption that there are no nested critical subspaces $U \subsetneq W$ with $\dim(W)-\dim(U)=1$. Indeed, critical subspaces of the restriction are precisely original critical subspaces contained in $V$, while critical subspaces of the quotient correspond to original critical subspaces containing $V.$

The induction hypothesis thus applies to $(\textbf{R}^{(k)},p)$ and $(\tilde{\textbf{Q}}^{(k)},p).$ Moreover, the limit of $\tilde Q_i^{(k)}$ is the same as $Q_i^{(k)}$, since $$\sum_{i=1}^m p_i(Q_i^{(k)})^*Q_i^{(k)} \rightarrow_{k \rightarrow +\infty}\mathrm{id}_{E^\perp}.$$
Letting $k \rightarrow +\infty$, neither limiting block of $C_i$ (respectively on $E$ and $E^\perp$) has an independent line. Since every $C_i^*C_i$ is block diagonal, an independent line on $H$ would force an independent line either on $E$ or $E^\perp$, which is impossible.
\end{proof}

\subsection{Spectral gap}

One of the main new tools employed in \cite{Stability_Extremizable_BL} is the local Hermite analysis conducted to understand the kernel of the quadratic form obtained by considering the logarithmic deficit. In our current context, for $(\mathbf{C},p)$ a geometric (GS) Brascamp-Lieb datum, there are no independent subspaces by \cref{NoNested_Equiv_NoIndependence_Geo} and therefore, the kernel of the operators corresponding to $j$-th degree, with $j \ge 3$, is $\{0\}$ by \cite[Lemma 3.8]{Stability_Extremizable_BL}. It is then natural to expect that the spectral gap at order $j \ge 3$ is dominated by the one at order $3$ (see \cite[Theorem 3.13]{Stability_Extremizable_BL}).

For $(\mathbf{C},p)$ a finite Brascamp-Lieb datum, define the maps $$T_{k,\mathbf{C}}: \bigoplus_{i=1}^m \mathrm{Sym}^k(H_i)\rightarrow \mathrm{Sym}^k(H), \quad T_{k,\mathbf{C}}(v)=\sum_{i=1}^m p_i\big(((C_iC_i^*)^{-1/2}C_i)^*\big)^{\otimes k}v_i,$$ and $$T_{k,\mathbf{C}}^*: \mathrm{Sym}^k(H) \rightarrow \bigoplus_{i=1}^m \mathrm{Sym}^k(H_i), \quad T_{k,\mathbf{C}}^*(v)=\big(((C_iC_i^*)^{-1/2}C_i)^{\otimes k}v\big)_{1 \le i \le m},$$ which is the adjoint of $T_{k,\mathbf{C}}$ with respect to the inner product $$\langle v,w\rangle_p=\sum_{i=1}^m p_i \langle v_i,w_i\rangle \quad \forall\, v,w \in \bigoplus_{i=1}^m \mathrm{Sym}^k(H_i).$$

\begin{lemma} \label{Strict_Spectral_Gap}
    Let $(\mathbf{C},p)$ a geometric Brascamp-Lieb datum. Then, $$\Big\|\sum_{i=1}^m p_i (C_i^*C_i)^{\otimes 3}\Big\|<1,$$ if and only if there are no independent lines. Moreover, $$\Big\|\sum_{i=1}^m p_i(C_i^*C_i)^{\otimes (j+1)}\Big\| \le \Big\|\sum_{i=1}^m p_i(C_i^*C_i)^{\otimes j}\Big\|, \quad \forall\, j \ge 1.$$
\end{lemma}

\begin{proof}
     Observe that $$\sum_{i=1}^m p_i(C_i^*C_i)^{\otimes (j+1)} \le \sum_{i=1}^m p_i(C_i^*C_i)^{\otimes j} \otimes \mathrm{id}_H \le \mathrm{id}_{\mathrm{Sym}^{j+1}(H)}.$$ This proves the second statement, while the first statement is a consequence of the previous and the following claim:
    $$\ker\Big(\mathrm{Id}-\sum_{i=1}^m p_i (C_i^*C_i)^{\otimes 3}\Big)=\ker(\mathrm{Id}-T_{3,\mathbf{C}}T_{3,\mathbf{C}}^*)=\{0\},$$ if and only if there are no independent lines. This claim can be deduced from \cite[Lemma 3.8]{Stability_Extremizable_BL} but for convenience, we give a simpler self-contained proof. If $v \ne 0$ satisfies that $C_i^*C_iv \in \{0,v\}$ for every $i$, then $v^{\otimes 3}$ is an eigenvector for $\sum_{i=1}^m p_i(C_i^*C_i)^{\otimes 3}$ associated to the eigenvalue $1$, by using the geometricity of $(\mathbf{C},p).$ Conversely, suppose that $$\sum_{i=1}^m p_i(C_i^*C_i)^{\otimes 3}w=w \quad \text{ for some non-zero } w \in \mathrm{Sym}^{\otimes 3}(H).$$ As $$\sum_{i=1}^m p_i(C_i^*C_i)^{\otimes 3} \le \sum_{i=1}^m p_i(C_i^*C_i \otimes \mathrm{id}_H \otimes \mathrm{id}_H)=\mathrm{id}_{\mathrm{Sym}^3(H)},$$ equality implies $$(C_i^*C_i)^{\otimes 3}w=(C_i^*C_i \otimes \mathrm{id}_H \otimes \mathrm{id}_H)w \quad \forall\, 1 \le i \le m.$$ By symmetry, this implies that $$w=(C_i^*C_i)^{\otimes 3}w+(\mathrm{id}_H-C_i^*C_i)^{\otimes 3}w.$$ Define the homogeneous cubic function $$q(x)=\langle w, x \otimes x \otimes x\rangle \quad \forall\, x \in H.$$ Then, $w \ne 0$ implies that $q$ is a non-zero function, and taking $v\in \arg \max_{x \in H,|x|=1}|q(x)|$ we get $$|q(v)|=|q(C_i^*C_iv)+q((\mathrm{id}_H-C_i^*C_i)v)| \le |q(v)| \Big(|C_i^*C_iv|^3+|(\mathrm{id}_H-C_i^*C_i)v|^3 \Big).$$ As $1=|v|^2=|C_i^*C_iv|^2+|(\mathrm{id}_H-C_i^*C_i)v|^2$, this means that for each $1 \le i \le m$, $$\text{either } |(\mathrm{id}_H-C_i^*C_i)v|=0 \text{ or } |C_i^*C_iv|=0,$$ or in other words, $C_i^*C_iv \in \{0,v\}$ for any $1 \le i \le m.$ 
\end{proof}

By the previous lemma, we also obtain a spectral gap for Brascamp-Lieb data that are up to an equivalence ``near'' a (GS) Brascamp-Lieb datum. 

\begin{proposition} \label{Spectral_Nbd_NoIndependency}
    Assume that $(\mathbf{C}',p)$ is a (GS) Brascamp-Lieb datum. Then, there exist $\eta,c>0$ such that every equivalent datum $(\mathbf{C},p)$, with $\sum_{i=1}^m p_iC_i^*C_i=\mathrm{id}_H$ and $\mathrm{BL}(\mathbf{C},p) \le 1+\eta$, satisfies 
    $$\Big\|\sum_{i=1}^m p_i \big([(C_iC_i^*)^{-1/2}C_i]^* (C_iC_i^*)^{-1/2}C_i \big)^{\otimes 3} \Big\| \le 1-c.$$ Therefore, $$\Big\|\sum_{i=1}^m p_i \big([(C_iC_i^*)^{-1/2}C_i]^* (C_iC_i^*)^{-1/2}C_i \big)^{\otimes j} \Big\| \le 1-c, \quad j \ge 3,$$
    and consequently, for $u_i \in L^2(\gamma_{H_i})$ orthogonal to all polynomials of degree at most two, $$\Big\|\sum_{i=1}^m p_iu_i((C_iC_i^*)^{-1/2}C_ix)\Big\|_{L^2(\gamma_H)}^2 \le (1-c)\sum_{i=1}^m p_i \|u_i\|_{L^2(\gamma_{H_i})}^2.$$
\end{proposition}

\begin{proof}
    Suppose by contradiction that the previous statement does not hold true. Then, we could find a sequence of Brascamp-Lieb datum $(\mathbf{C}^{(k)},p)$, such that $$C_i^{(k)}=D_i^{(k)}C_i'(D^{(k)})^{-1} \text{ satisfying } \sum_{i=1}^m p_i(C_i^{(k)})^*C_i^{(k)}=\mathrm{id}_H, \quad \mathrm{BL}(\mathbf{C}^{(k)},p) \rightarrow_{k \rightarrow +\infty}1,$$ and \begin{equation} \label{Failure_SP_Atlimit} \Big\|\sum_{i=1}^m p_i \big([(C_i^{(k)}(C_i^{(k)})^*)^{-1/2}C_i^{(k)}]^* (C_i^{(k)}(C_i^{(k)})^*)^{-1/2}C_i^{(k)} \big)^{\otimes 3} \Big\| \rightarrow_{k \rightarrow +\infty}1.\end{equation}  By \cref{Compactness_under_NoIndependence}, setting $(\mathbf{C},p)$ to be a limit of $(\mathbf{C}^{(k)},p)$, $(\mathbf{C},p)$ is a geometric Brascamp-Lieb datum with no independent lines. Moreover, as $C_iC_i^*=\mathrm{id}_{H_i}$ by geometricity, we obtain by \cref{Failure_SP_Atlimit} that $$\Big\|\sum_{i=1}^m p_i(C_i^*C_i)^{\otimes 3}\Big\|=1,$$ which contradicts \cref{Strict_Spectral_Gap}. 
    Hence, $$\Big\|\sum_{i=1}^m p_i \big([(C_iC_i^*)^{-1/2}C_i]^* (C_iC_i^*)^{-1/2}C_i \big)^{\otimes j} \Big\| \le \Big\|\sum_{i=1}^m p_i \big([(C_iC_i^*)^{-1/2}C_i]^* (C_iC_i^*)^{-1/2}C_i \big)^{\otimes 3} \Big\| \le  1-c, $$ for any $j \ge 3.$ 
    
    Finally, the last consequence follows by the usual Hermite polynomials computation. Recall that for any $v \in \mathrm{Sym}^k(\mathbb{R}^n)$, set $$I_k^{(n)}(v)(x)=\sum_{j_1,\cdots,j_k=1}^n v_{j_1\cdots j_k}(-1)^k e^{|x|^2/2} \frac{\partial^k}{\partial x_{j_1}\cdots \partial x_{j_k}}e^{-|x|^2/2}.$$ In addition, $$L^2(\gamma_n)=\bigoplus_{k=0}^{\infty} I_k^{(n)}(\mathrm{Sym}^k(\mathbb{R}^n)).$$
    If $u=(u_1,\cdots,u_m)$ is orthogonal to all polynomials of degree at most two, $$u_i=\sum_{k=3}^{+\infty} I_k^{(n_i)}(u_i^{(k)}),$$ so that by \cite[Lemma 3.1]{Stability_Extremizable_BL}, $$\sum_{i=1}^m p_iu_i((C_iC_i^*)^{-1/2}C_ix)=\sum_{k=3}^{+\infty}I_k^{(n)}\Big(\sum_{i=1}^m p_i \big[\big((C_iC_i^*)^{-1/2}C_i \big)^*\big]^{\otimes k}u_i^{(k)}\Big).$$ Hence, \begin{equation} \label{Spectral_Gap_Perp2ndDPoly} \begin{array}{lll}
    \ds \Big\|\sum_{i=1}^m p_iu_i((C_iC_i^*)^{-1/2}C_ix)\Big\|_{L^2(\gamma_H)}^2 &=& \ds \sum_{k=3}^{+\infty} k! \Big\|\sum_{i=1}^m p_i\big[\big((C_iC_i^*)^{-1/2}C_i \big)^*\big]^{\otimes k} u_i^{(k)}\Big\|^2 \\ 
    \nm 
    &=& \ds \sum_{k=3}^{+\infty}k!\|T_{k,\mathbf{C}}u^{(k)}\|^2  \\
    \nm 
    &\le& \ds \sum_{k=3}^{+\infty} k! (1-c)\sum_{i=1}^m p_i\|u_i^{(k)}\|_2^2=(1-c)\sum_{i=1}^m p_i\|u_i\|_{L^2(\gamma_{H_i})}^2,
    \end{array}\end{equation} since $$T_{k,\mathbf{C}}T_{k,\mathbf{C}}^*=\sum_{i=1}^m p_i \big([(C_iC_i^*)^{-1/2}C_i]^* (C_iC_i^*)^{-1/2}C_i \big)^{\otimes k}.$$
\end{proof}

\subsection{Proof of \cref{Equiv_Criterion_GaussianStab}}

A useful notion of distance that will be employed is the Hellinger distance. 

\begin{definition}
    The Hellinger distance between two probability measures $P(x)=p(x)\, dx$ and $Q(y)=q(y)\, dy$ is defined as $$H_{\text{Hellinger}}^2(P,Q)=\frac12 \int \Big(\sqrt{p(x)}-\sqrt{q(x)}\Big)^2\, dx=1-\int \sqrt{p(x)q(x)}\, dx. $$
\end{definition}

\begin{definition}
    Let $(\mathbf{C},p)$ a Brascamp-Lieb datum and $(f_i)_{1 \le i \le m}$ a tuple of normalized inputs. We define $$\tilde A_C[(f_i)_{1 \le i \le m}]=\inf_{a \in H,A_i>0}\sum_{i=1}^m p_i H_{\text{Hellinger}}^2(f_i\, dx_i,\gamma_{A_i,C_ia}).$$ 
\end{definition}

Let us prove that $\tilde A_C[(f_i)_{1 \le i \le m}]$ is always attained. 

\begin{lemma} \label{Nearest_Compatible_Gaussian}
    For every tuple of probability densities $(f_i)_{1 \le i \le m}$, there exists a normalized non-degenerate Gaussian tuple that attains $\tilde A_C[(f_i)_{1 \le i \le m}]$. If the nearest Gaussian is $(\gamma_{n_i})_{1 \le i \le m}$ and $h_i:=\sqrt{f_i/\gamma_{n_i}}-1$, then $$\int h_i\, d\gamma_{n_i}=-\frac12 \|h_i\|_{L^2(\gamma_{n_i})}^2, \quad \int h_i(yy^*-\mathrm{id}_{H_i})\, d\gamma_{n_i}=0 \text{ and } \sum_{i=1}^m p_iC_i^*\int_{H_i}yh_i(y)\, d\gamma_{n_i}(y)=0.$$
\end{lemma}

\begin{proof}
    Minimizing the Hellinger distance $$\|\sqrt{f}-\sqrt{g}\|_{L^2}^2,$$ is equivalent to maximizing $\langle \sqrt f,\sqrt g\rangle_{L^2}.$ This supremum is positive since $f \ge 0$ is not zero almost everywhere and every Gaussian is strictly positive. If $\varphi$ is bounded and supported in a ball of radius $R \ge 1$, \begin{equation} \label{Hellinger_Approx} |\langle \varphi,\sqrt{\gamma_{\Sigma,a}}\rangle_{L^2}| \le C_n \|\varphi\|_{L^\infty} \prod_{j=1}^n \min\{ \lambda_j^{1/4},R\lambda_j^{-1/4}\},\end{equation} where $\lambda_j, 1 \le j \le n$ denote the eigenvalues of $\Sigma.$ Indeed, we may bound each one-dimensional Gaussian integral $$\int_{-R}^R e^{-(x-a)^2/(4\lambda_j)}\, dx$$ both by $2R$ and by its integral on the whole real line, which is $2\sqrt{\pi}\lambda_j^{1/2}.$ For fixed $\eta>0$, we may approximate $\sqrt{f}$ in $L^2$ by such a $\varphi$ with $\|\sqrt f-\varphi\|_{L^2} \le \eta/2$, so that if $$\langle\sqrt{f},\sqrt{\gamma_{\Sigma,a}}\rangle_{L^2} \ge \eta \text{ then }  |\langle \varphi, \sqrt{\gamma_{\Sigma,a}}\rangle_{L^2}| \ge \eta/2.$$
    By \cref{Hellinger_Approx}, the eigenvalues are bounded above and away from zero. With these fixed bounds, $$|\langle \varphi,\sqrt{\gamma_{\Sigma,a}}\rangle_{L^2}| \rightarrow_{|a| \rightarrow +\infty}0.$$ Thus, both the mean and the covariance matrix lie in a compact subset of $\mathbb{R}^n \times \mathrm{Sym}_{>0}(n).$ As by dominated convergence, square roots of Gaussians depend continuously in $L^2$ both on the mean and its covariance in such a compact set, we conclude that any maximizing sequence has a convergent subsequence attaining the supremum.

Minimizing $\tilde A_C\big[(f_i)_{1 \le i \le m}\big]$ is equivalent to maximizing $$\sup_{a,A_i>0}\sum_{i=1}^m p_i \langle \sqrt{f_i},\sqrt{\gamma_{A_i,C_ia}}\rangle_{L^2}>0.$$
Along a maximizing sequence $(A_{i,k},C_ia_k)$, we pass to a subsequence where each $\langle \sqrt{f_i},\sqrt{\gamma_{A_{i,k},C_ia_k}}\rangle_{L^2}$ converges to some $\alpha_i \ge 0$. Set $I=\{1 \le i \le m: \alpha_i>0\}.$ Then, for $i \in I$, the previous compactness argument proves, up to taking another subsequence, that $$C_ia_k \rightarrow \mu_i, \quad  A_{i,k} \rightarrow A_i>0 \text{ as } k \rightarrow +\infty.$$  As the image of $a \mapsto (C_ia)_{i \in I}$ is closed, there exists $a_* \in H$ such that $C_ia_*=\mu_i$ for any $i \in I.$ For any index $i \not \in I$, we may choose arbitrary positive definite matrices so that $$\sum_{i \in I}p_i \alpha_i +\sum_{j \in I^c}p_j \langle \sqrt{f_j},\sqrt{\gamma_{A_j,C_ja_*}}\rangle_{L^2} \ge \sum_{i \in I}p_i\alpha_i=\sup_{a,B_i>0}\sum_{i=1}^m p_i \langle \sqrt{f_i},\sqrt{\gamma_{B_i,C_ia}}\rangle_{L^2},$$ with strict inequality unless $I=\{1,\cdots,m\}.$ This forces $I=\{1,\cdots,m\}$, since else it would contradict the fact that $(A_{i,k},C_ia_k)$ is a maximizing sequence. Therefore, we find a desired minimizing tuple $(\gamma_{A_i,C_ia_*})_{1 \le i \le m}.$

The first integral identity is a consequence of $$\int (1+h_i)^2\, d\gamma_{n_i}=1.$$ 
The other identities may be obtained by using that $$\frac d{dt}\sqrt{\gamma_{I_n+tS,tv}}(y)\Big|_{t=0}=\sqrt{\gamma_n(y)} \Big[ \frac12 \langle v,y\rangle +\frac14\big(y^TSy-\mathrm{Tr}(S)\big)\Big],$$ and varying first the covariance, then the common mean in the expression $$t \mapsto \sum_{i=1}^m p_i \int (1+h_i(y_i)) \sqrt{\gamma_{n_i}(y_i)} \sqrt{\gamma_{I_{n_i}+tS_i,tC_iv}(y_i)}\, dy_i.$$ 
\end{proof}

We also record the following useful Gaussian estimates which will allow to compare different reference measures. 

\begin{lemma} \label{Gaussian_Estimates_Taylor}
    Let $S \in \mathrm{Sym}_{>0}(n)$ such that $\|S-I_n\|_{\mathrm{op}} \le \frac14.$ Define $$r_S=\frac{\gamma_S}{\gamma_n}.$$ Then, there are constants uniformly in such $S$, for which $$r_S(y)=1+\frac12 \Big[ \big\langle (S-I_n)y,y \big\rangle-\mathrm{Tr}(S-I_n)\Big]+\mathcal R_S(y), \quad \|\mathcal R_S\|_{L^2(\gamma_n)} \le C\|S-I_n\|_{\mathrm{op}}^2,$$ and $$|\log r_S(y)| \le C\|S-I_n\|_{\mathrm{op}}(1+|y|^2).$$ For any polynomial $Q$ of degree at most two with coefficients in a fixed bounded set, $$\|Q(r_S-1)\|_{L^2(\gamma_n)} \le C\|S-I_n\|_{\mathrm{op}}, \quad \|Qr_S \mathbbm{1}_{\{|y|> R\}}\|_{L^2(\gamma_n)} \le Ce^{-cR^2} \quad \forall\, R \ge 1.$$
\end{lemma}

\begin{proof}
    Define $$S_t=(1-t)I_n+tS \quad \forall\, t \in [0,1].$$ Then, $\frac34 I_n \le S_t \le \frac54 I_n$, so that $$S_t^{-1}-\frac12 I_n \ge \frac3{10}I_n \quad \forall\, t \in [0,1].$$ Moreover, \begin{equation} \label{Completely_integrable} r_{S_t}(y)^2 \gamma_n(y)=(2\pi)^{-n/2}(\det S_t)^{-1}\exp \Big[ -\Big \langle \Big( S_t^{-1}-\frac12 I_n\Big)y,y\Big\rangle \Big] \le C_n e^{-3|y|^2/10} \quad \forall\, t \in [0,1].\end{equation} Define $$l_t(y)=\log r_{S_t}(y)=-\frac12 \log \det S_t+\frac12\langle (I_n-S_t^{-1})y,y\rangle \quad \forall\, y \in \mathbb{R}^n.$$ As $$\frac d{dt}S_t^{-1}=-S_t^{-1}(S-I_n)S_t^{-1}, \quad \frac d{dt}\log \det S_t=\mathrm{Tr}\big( S_t^{-1}(S-I_n)\big),$$ we obtain $$l_t'(y)=-\frac12 \mathrm{Tr}(S_t^{-1}(S-I_n))+\frac12 \langle S_t^{-1}(S-I_n)S_t^{-1}y,y\rangle \quad \forall\, y \in \mathbb{R}^n.$$ Then, a second differentiation gives $$l_t''(y)=\frac12 \mathrm{Tr}(S_t^{-1}(S-I_n)S_t^{-1}(S-I_n))-\langle S_t^{-1}(S-I_n)S_t^{-1}(S-I_n)S_t^{-1}y,y\rangle \quad \forall\, y \in \mathbb{R}^n.$$ As $\|S_t^{-1}\|_{\mathrm{op}} \le 4/3$, we find that $$|l_t'(y)| \le C_n \|S-I_n\|_{\mathrm{op}}(1+|y|^2), \quad |l_t''(y)| \le C_n \|S-I_n\|_{\mathrm{op}}^2 (1+|y|^2) \quad \forall\, y \in \mathbb{R}^n.$$ Now, $r_{S_t}'=r_{S_t}l_t'$ and $r_{S_t}''=r_{S_t}((l_t')^2+l_t'')$, so that $$|r_{S_t}'(y)| \le C_n\|S-I_n\|_{\mathrm{op}}(1+|y|^2)r_{S_t}(y), \quad |r_{S_t}''(y)| \le C_n\|S-I_n\|_{\mathrm{op}}^2(1+|y|^4)r_{S_t}(y).$$ 
    By \cref{Completely_integrable}, $$\sup_{0 \le t \le 1}\|r_{S_t}''\|_{L^2(\gamma_n)} \le C_n \|S-I_n\|_{\mathrm{op}}^2.$$ Likewise for $Q$ a polynomial of degree at most two with bounded coefficients, $$\sup_{0 \le t \le 1}\|Qr_{S_t}'\|_{L^2(\gamma_n)} \le C_n\|S-I_n\|_{\mathrm{op}}.$$ 
    By the integral form of Taylor's formula, $$r_S(y)=1+l_0'(y)+\int_0^1 (1-t)r_{S_t}''(y)\, dt=1+\frac12 \Big( \langle (S-I_n)y,y\rangle -\mathrm{Tr}(S-I_n) \Big)+\mathcal R_S(y),$$ where $\mathcal R_S(y)=\int_0^1 (1-t)r_{S_t}''(y)\, dt$ satisfies that $$\|\mathcal R_S\|_{L^2(\gamma_n)} \le \int_0^1 (1-t)\|r_{S_t}''\|_{L^2(\gamma_n)}\, dt \le C_n\|S-I_n\|_{\mathrm{op}}^2,$$ using here Minkowski's integral inequality. Additionally, $$|\log r_S(y)|=\Big| \int_0^1 l_t'(y)\, dt \Big| \le C_n\|S-I_n\|_{\mathrm{op}}(1+|y|^2).$$ For the polynomial estimates, we have $$Q(y)(r_S(y)-1)=\int_0^1 Q(y)r_{S_t}'(y)\, dt \Longrightarrow \|Q(r_S-1)\|_{L^2(\gamma_n)} \le \int_0^1 \|Qr_{S_t}'\|_{L^2(\gamma_n)}\, dt \le C_n\|S-I_n\|_{\mathrm{op}}.$$  Finally, $$\begin{array}{lll}
    \ds \|Qr_S\mathbbm{1}_{\{|y|>R\}}\|_{L^2(\gamma_n)}^2 \le   C\int_{|y|>R}(1+|y|^4)e^{-3|y|^2/10}\, dy \le Ce^{-3R^2/20}\int_{\mathbb{R}^n}(1+|y|^4)e^{-3|y|^2/20}\, dy \\
    \nm 
    \ds \Longrightarrow \|Qr_S\mathbbm{1}_{\{|y|>R\}}\|_{L^2(\gamma_n)} \le Ce^{-3R^2/40}.
    \end{array}$$
\end{proof}

We first estimate the squared Hellinger distance in \eqref{eq:stability}, while the deficit of a nearest compatible Gaussian tuple is estimated in \eqref{More_than_quantitative}. This will prove the implication (i) to (iii) of \cref{Equiv_Criterion_GaussianStab}.

\begin{theorem} \label{Quantitative_Non_Extremizable_Stability}
    Let $(\mathbf{C},p)$ a (GS) Brascamp-Lieb datum. Then, there exists a constant $c_{\mathrm{st}}=c_{\mathrm{st}}(\mathbf{C},p)>0$ such that, for any $(f_i)_{1 \le i \le m}$ integrable with $f_i \ge 0$ and $0<\int_{\mathbb{R}^{n_i}}f_i<+\infty$, $$1-\frac1{\mathrm{BL}(\mathbf{C},p)}\cdot \frac{\ds \int_{\mathbb{R}^n}\prod_{i=1}^m f_i(C_ix)^{p_i}\, dx}{\ds \prod_{i=1}^m \Big(\int_{\mathbb{R}^{n_i}}f_i\Big)^{p_i}} \ge c_{\mathrm{st}}\tilde A_C\Big[ \Big(\frac{f_i}{\|f_i\|_{L^1}}\Big)_{1 \le i \le m} \Big].$$ 
\end{theorem}

\begin{proof}
By homogeneity, we may assume that $\int_{H_i} f_i(y_i)\, dy_i=1.$ 

\textbf{Step 1 (Local to global):}
We claim that it suffices to prove the local version of the inequality, \textit{i.e.} there exist $c,\epsilon_0>0$ such that $$\tilde A_C\big[ (f_i)_{1 \le i \le m}\big] \le \epsilon_0^2,$$ implies that $$1-\frac1{\mathrm{BL}(\mathbf{C},p)} \int_{\mathbb{R}^n}\prod_{i=1}^m f_i(C_ix)^{p_i}\, dx \ge c\tilde A_C[(f_i)_{1 \le i \le m}].$$
Indeed, we may choose a centered normalized Gaussian tuple $(\tilde g_i)_{1 \le i \le m}$, such that $$\int_{\mathbb{R}^n}\prod_{i=1}^m \tilde g_i(C_ix)^{p_i}\, dx \ge (1-\eta)\mathrm{BL}(\mathbf{C},p).$$ For $t>0$, define $$\tilde g_{j,t}(y_j)=t^{-n_j/2}\tilde g_j(y_j/\sqrt t) \quad \forall\, y_j \in H_j.$$  
Then, Ball's convolution inequality (see \cite[Lemma 6.1]{BCCT}) states that for normalized inputs $(g_i)_{1 \le i \le m}, (g_i')_{1 \le i \le m}$, $$\int_{\mathbb{R}^n}\prod_{i=1}^m (g_i *g_i')(C_ix)^{p_i}\, dx \ge \frac{\ds \int_{\mathbb{R}^n}\prod_{i=1}^mg_i(C_ix)^{p_i}\, dx \int_{\mathbb{R}^n}\prod_{i=1}^m g_i'(C_ix)^{p_i}\, dx}{\mathrm{BL}(\mathbf{C},p)},$$ which in particular gives $$\int_{\mathbb{R}^n}\prod_{i=1}^m (f_i * \tilde g_{i,t})(C_ix)^{p_i}\, dx \ge (1-\eta) \int_{\mathbb{R}^n}\prod_{i=1}^m f_i(C_ix)^{p_i}\, dx,$$ so that \begin{equation} \label{Deficit_Under_Convolution} 1-\frac1{\mathrm{BL}(\mathbf{C},p)}\int_{\mathbb{R}^n}\prod_{i=1}^m (f_i * \tilde g_{i,t})(C_ix)^{p_i}\, dx \le 1-\frac1{\mathrm{BL}(\mathbf{C},p)}\int_{\mathbb{R}^n}\prod_{i=1}^m f_i(C_ix)^{p_i}\, dx+\eta.\end{equation} 
Notice that $t \mapsto \tilde A_C[(f_i * \tilde g_{i,t})_{1 \le i \le m}]$ is continuous by $L^1$ continuity of $t \mapsto f_i * \tilde g_{i,t}$, and converges to $0$ as $t \rightarrow +\infty$, since $$\|f_i * \tilde g_{i,t}-\tilde g_{i,t}\|_{L^1} \le \int_{H_i}f_i(y)\Big\|\tilde g_i\big(\cdot-\frac y{\sqrt t}\big)-\tilde g_i\Big\|_{L^1} \, dy \rightarrow_{t \rightarrow +\infty}0,$$ the integrand being bounded by $2f_i(y).$ 

Hence, assuming the local quantitative stability, if $$\tilde A_C[(f_i)_{1 \le i \le m}]> \epsilon_0^2,$$ there exists $T>0$ such that $\tilde A_C[(f_i *\tilde g_{i,T})_{1 \le i \le m}]=\epsilon_0^2$ by continuity, which gives by \cref{Deficit_Under_Convolution} that $$1-\frac1{\mathrm{BL}(\mathbf{C},p)}\int_{\mathbb{R}^n}\prod_{i=1}^m f_i(C_ix)^{p_i}\, dx+\eta \ge c_{\mathrm{st}}\epsilon_0^2 \ge c_{\mathrm{st}}\min\Big\{ \frac{\epsilon_0^2}{\sum_{i=1}^m p_i},1\Big\} \tilde A_C[(f_i)_{1 \le i \le m}].$$ 
Letting $\eta \downarrow 0$ concludes the first step.

\textbf{Step 2 (Change of variables):} 
By \cref{Nearest_Compatible_Gaussian}, we denote by $(g_i)_{1 \le i \le m}$ the tuple of nearest compatible Gaussians for the tuple $(f_i)_{1 \le i \le m}$, with each $g_i$ having covariance matrix $A_i^{-1} \in \mathrm{Sym}_{>0}(H_i)$ and mean $C_ia \in H_i$ for some $a \in H.$ In other words, $$g_i(y_i)=(2\pi)^{-n_i/2}\det(A_i)^{1/2}\exp \Big[ -\frac12\langle A_i(y_i-C_ia),y_i-C_ia\rangle \Big] \quad \forall\, 1 \le i \le m.$$ To be able to reduce to Hellinger perturbations of the standard Gaussian input $(\gamma_{n_i})_{1 \le i \le m}$,  we use the standard affine change of variables. 

More precisely, set $$M=\sum_{i=1}^m p_iC_i^*A_iC_i,\quad \tilde C_i=A_i^{1/2}C_iM^{-1/2} \quad \forall\, 1 \le i \le m.$$ Then, $$\sum_{i=1}^m p_i\tilde C_i^*\tilde C_i=\mathrm{id}_H,$$ and by \cref{Equivalence_BL_Constants_Lemma}, $$\frac{\det(M)^{1/2}}{\prod_{i=1}^m \det(A_i)^{p_i/2}}\mathrm{BL}(\mathbf{C},p)=\mathrm{BL}(\tilde{\mathbf{C}},p).$$ 

Set $F_i(y_i)=(\det A_i)^{-1/2}f_i(A_i^{-1/2}y+C_ia)$ for any $1 \le i \le m.$ Then, the nearest compatible Gaussian tuple to $(F_i)_{1 \le i \le m}$ is $(\gamma_{n_i})_{1 \le i \le m}$, so that $$\tilde A_C[(f_i)_{1 \le i \le m}]=\tilde A_{\tilde C}[(F_i)_{1 \le i \le m}]=\frac12\sum_{i=1}^m p_i \Big\|\sqrt{F_i/\gamma_{n_i}}-1\Big\|_{L^2(\gamma_{n_i})}^2,$$ while $$\int_{\mathbb{R}^n} \prod_{i=1}^m F_i(\tilde C_ix)^{p_i}\, dx=\frac{\det(M)^{1/2}}{\prod_{i=1}^m \det(A_i)^{p_i/2}}\cdot \int_{\mathbb{R}^n}\prod_{i=1}^m f_i(C_ix)^{p_i}\,dx.$$    
Hence, it suffices to prove that for any fixed (GS) Brascamp-Lieb datum $(\mathbf{C},p)$, there exist $\epsilon_0=\epsilon_0(\mathbf{C},p)>0$ and $c_{\mathrm{st}}=c_{\mathrm{st}}(\mathbf{C},p)>0$ such that \begin{equation} \label{Local_Stab_StandardGaussian} 1-\frac1{\mathrm{BL}(\tilde{\mathbf{C}},p)}\ds \int_{\mathbb{R}^n} \prod_{i=1}^m F_i(\tilde C_ix)^{p_i}\, dx \ge \frac{c_{\mathrm{st}}}2\sum_{i=1}^m p_i \Big\|\sqrt{F_i/\gamma_{n_i}}-1\Big\|_{L^2(\gamma_{n_i})}^2,\end{equation} whenever $$\tilde A_{\tilde C}[(F_i)_{1 \le i \le m}]=\frac12\sum_{i=1}^m p_i \Big\|\sqrt{F_i/\gamma_{n_i}}-1\Big\|_{L^2(\gamma_{n_i})}^2 \le \epsilon_0^2,$$ for any Brascamp-Lieb datum $(\tilde{\mathbf{C}},p)$ with $\sum_{i=1}^m p_i \tilde C_i^* \tilde C_i=\mathrm{id}_H$, that is equivalent to $(\mathbf{C},p).$

\textbf{Step 3 (Uniform local Gaussian stability):}
This step is dedicated to the proof of the following proposition.

\begin{proposition} \label{Uniform_Local_GS}
Fix $(\textbf{G},p)$ a (GS) geometric Brascamp-Lieb datum.
Then there exist a neighborhood $\mathcal U$ of $\textbf{G}$ and constants $\mu,c \text{ and } \epsilon_0>0$, depending on $(\textbf{G},p)$, such that for any $(\mathbf{C},p)$ with $\mathbf{C} \in \mathcal U$ satisfying $$\sum_{i=1}^m p_iC_i^*C_i=\mathrm{id}_H \text{ and } \mathrm{BL}(\mathbf{C},p) \le 1+\mu,$$ and for any $(F_i)_{1 \le i \le m}$ tuple of probability densities such that $(\gamma_{n_i})_{1 \le i \le m}$ is a minimizer of $\tilde A_C((F_i)_{1 \le i \le m})<\epsilon_0^2$, one has $$\mathrm{BL}(\mathbf{C},p)-\int_{\mathbb{R}^n}\prod_{i=1}^m F_i(C_ix)^{p_i}\, dx \ge c\Big(\tilde A_C[(F_i)_{1 \le i \le m}]+\mathrm{BL}(\mathbf{C},p)-1\Big).$$
\end{proposition}

Let us first fix the neighborhood $\mathcal U.$ We choose $\mathcal U$, so that for any Brascamp-Lieb datum $(\mathbf{C},p)$ with $\mathbf{C} \in \mathcal U$ satisfying $$\sum_{i=1}^m p_iC_i^*C_i=\mathrm{id}_H \text{ and } \mathrm{BL}(\mathbf{C},p) \le 1+\eta,$$ one has \begin{equation} \label{Spectral_Gap_assumption} \Big\|\sum_{i=1}^m p_i \big([(C_iC_i^*)^{-1/2}C_i]^* (C_iC_i^*)^{-1/2}C_i \big)^{\otimes j} \Big\| \le 1-c_0, \quad j \ge 3,\end{equation} and for any $S \subset \{1,\cdots,m\}$ with $\sum_{i \in S}p_i \le 1$, \begin{equation} \label{Remaining_SumProj_LargeEnough} \sum_{j \not \in  S}p_jC_j^*C_j\ge \lambda \mathrm{id}_{H},\end{equation} for a fixed $\lambda>0.$ Indeed, the first property is a consequence of \cref{Strict_Spectral_Gap} which implies that $$\Big\|\sum_{i=1}^m p_i(G_i^*G_i)^{\otimes 3}\Big\| \le 1-2c_0,$$ so that by continuity, there exists a sufficiently small neighborhood $\mathcal U$ such that for $\mathbf{C} \in \mathcal U$, $$\Big\|\sum_{i=1}^m p_i \big([(C_iC_i^*)^{-1/2}C_i]^* (C_iC_i^*)^{-1/2}C_i \big)^{\otimes j} \Big\| \le  \Big\|\sum_{i=1}^m p_i \big([(C_iC_i^*)^{-1/2}C_i]^* (C_iC_i^*)^{-1/2}C_i \big)^{\otimes 3} \Big\| \le 1-c_0,$$ for any $j \ge 3.$ For the second property, if $\sum_{i \in S}p_i<1,$ $$\sum_{j \notin S}p_jG_j^*G_j \ge \Big(1-\sum_{i \in S}p_i\Big)\mathrm{id}_H.$$ If $\sum_{i \in S}p_i=1$, $$\sum_{j \notin S}p_jG_j^*G_j>0,$$ as if $v \in \ker(\sum_{j \notin S}p_jG_j^*G_j), v \ne 0$, then $$G_jv=0 \quad \forall\, j \notin S, \quad \sum_{i \in S}p_i|G_iv|^2=|v|^2 \Longrightarrow G_i^*G_iv=v \quad \forall\, i \in S.$$  This would prove the existence of an independent line, in contradiction with the assumption that $(\textbf{G},p)$ is (GS).

Set $\epsilon=\sqrt{2\tilde A_C[(F_i)_{1 \le i \le m}]} \in (0,\sqrt2 \epsilon_0)$ and $h_i=\sqrt{F_i/\gamma_{n_i}}-1$ for any $1 \le i \le m,$ so that $$\epsilon^2=\sum_{i=1}^m p_i \|h_i\|_{L^2(\gamma_{n_i})}^2.$$ Finally, define $$\tau^2=\epsilon^2+\mathrm{BL}(\mathbf{C},p)-1.$$ 

By \cref{Datum_Stability}, $$\max_{1 \le i \le m}\|C_iC_i^*-\mathrm{id}_{H_i}\|_{\mathrm{HS}} \le C\sqrt{\log \mathrm{BL}(\mathbf{C},p)} \le C\tau.$$ 

\textit{Step 3.1 (Restricting to a uniform ball):}
Choose a sufficiently large fixed $K$ and put $$R^2=K\log(1/\tau), \quad h_{i,R}=h_i(y)\mathbbm{1}_{\{|y| \le R\}} \text{ and } F_{i,R}(y_i)=\gamma_{n_i}(y)(1+h_{i,R}(y_i))^2.$$ Then, $$\int F_{i,R}=1-\int_{\{|y|>R\}}h_i^2 \, d\gamma_{n_i}+O(\|h_i\|_{L^2(\gamma_{n_i})}e^{-cR^2}),$$ by \cref{Nearest_Compatible_Gaussian} and Cauchy-Schwarz, as $$\int F_{i,R}=1-\int_{\{|y|>R\}}h_i^2 \, d\gamma_{n_i}+\int h_i^2\, d\gamma_{n_i}+2\int_{\{|y| \le R\}}h_i\, d\gamma_{n_i}=1-\int_{\{|y|>R\}}h_i^2 \, d\gamma_{n_i}-2\int_{\{|y|>R\}}h_i\, d\gamma_{n_i}.$$ Set $$E_R=\{x : \max_{1 \le i \le m}|C_ix|>R\}.$$ We claim that $$\Big| \int_{\mathbb{R}^n}\prod_{i=1}^m F_i(C_ix)^{p_i}\, dx-\int_{\mathbb{R}^n} \prod_{i=1}^m F_{i,R}(C_ix)^{p_i}\, dx\Big|=o(\tau^2).$$ Over $E_R^c$, the two integrands coincide so it suffices to individually bound the integrals over $E_R$ of either tuples $(F_i)_{1 \le i \le m}$ and $(F_{i,R})_{1 \le i \le m}.$ Denoting simultaneously $\psi_i=h_i$ or $h_{i,R}$, we may partition the integral domain according to $$S=\Big\{i: |\psi_i(C_ix)| \ge \frac14\Big\},$$ or to be more precise, 
\begin{multline*}
\ds \sum_{S \subset \{1,\cdots,m\}} \int_{E_R}  \ds \prod_{i \in S}\Big[ (1+\psi_i(C_ix))^2 \gamma_{n_i}(C_ix)\mathbbm{1}_{\{|\psi_i(C_ix)|>\frac14\}}\Big]^{p_i} \\
\nm 
\ds 
\prod_{j \in S^c}\Big[ (1+\psi_j(C_jx))^2 \gamma_{n_j}(C_jx)\mathbbm{1}_{\{|\psi_j(C_jx)| \le \frac14\}}\Big]^{p_j}\, dx.
\end{multline*}
Note that $$\int (1+\psi_i)^2\mathbbm{1}_{\{|\psi_i|>\frac14\}}\, d\gamma_{n_i} \le C\int h_i^2 \, d\gamma_{n_i}, \quad (1+\psi_j)^2\mathbbm{1}_{\{|\psi_j| \le \frac14 \}}\gamma_{n_j} \le C\gamma_{n_j}.$$ 
If $\sum_{i \in S}p_i>1$, we may apply the Brascamp-Lieb inequality to bound the corresponding integral by $$C \cdot \mathrm{BL}(\mathbf{C},p)\prod_{i \in S}\epsilon^{2p_i}=o(\tau^2).$$ If $\sum_{i \in S}p_i \le 1$, we have that $$x \in E_R \Longrightarrow |x| \ge cR \text{ where } c=\inf_{|y|=1}\max_{1 \le i \le m}|C_iy|>0,$$ as $\bigcap_{i=1}^m \ker(C_i)=\{0\}$, which implies by \cref{Remaining_SumProj_LargeEnough} that $$\sum_{j \notin S}p_j|C_jx|^2 \ge \lambda |x|^2 \ge cR^2.$$ Hence, splitting $\gamma_{n_j}=e^{-\frac14|y_j|^2}\cdot e^{-\frac14|y_j|^2}$, we use the previous bound on the one hand and apply the Brascamp-Lieb inequality to $\big( ((1+\psi_i)^2\gamma_{n_i} \mathbbm{1}_{\{|\psi_i|>1/4\}})_{i \in S}, (\gamma_{2I_{n_j}})_{j \not \in S}\big)$ on the other hand. This bounds the corresponding integral by $$C\cdot \mathrm{BL}(\mathbf{C},p)e^{-cR^2}\prod_{i \in S}\epsilon^{2p_i} =o(\tau^2),$$ taking $K$ large enough such that this holds for every $S \subset \{1,\cdots,m\}$ with $\sum_{i \in S}p_i\le 1$.

\textit{Step 3.2 (Some useful estimates):} Let $r_i=\gamma_{C_iC_i^*}/\gamma_{n_i}$. Then, by \cref{Gaussian_Estimates_Taylor}, $$\int h_i(C_ix)\, d\gamma_n(x)=-\frac12 \|h_i\|_{L^2(\gamma_{n_i})}^2+O\big(\|h_i\|_{L^2(\gamma_{n_i})}(\mathrm{BL}(\mathbf{C},p)-1)\big),$$ and $$\Big| \int_{\{|y|>R\}}h_i(y) r_i(y)\, d\gamma_{n_i}(y)\Big| \le C\|h_i\|_{L^2(\gamma_{n_i})}e^{-cR^2} \text{ by Cauchy-Schwarz and \cref{Gaussian_Estimates_Taylor}}.$$ To justify the first expression, we notice that $$\begin{array}{lll}
\ds \int h_i(C_ix)\, d\gamma_n(x) &=& \ds \int h_i(y)r_i(y)\, d\gamma_{n_i}(y)=\int h_i(y)\, d\gamma_{n_i}(y)+\frac12 \int h_i(y) \big[ \langle (S_i-I_{n_i})y,y\rangle \\ \\
\nm
&& \ds -\mathrm{Tr}(S_i-I_{n_i})\big] \, d\gamma_{n_i}+\int h_i \mathcal R_{S_i}\, d\gamma_{n_i}=-\frac12 \|h_i\|_{L^2(\gamma_{n_i})}^2+\int h_i \mathcal R_{S_i}\, d\gamma_{n_i},
\end{array}$$ using \cref{Nearest_Compatible_Gaussian} and $$\Big|\int h_i \mathcal R_{S_i}\, d\gamma_{n_i}\Big| \le \|h_i\|_{L^2(\gamma_{n_i})}\|\mathcal R_{S_i}\|_{L^2(\gamma_{n_i})} \le C\|h_i\|_{L^2(\gamma_{n_i})}\|C_iC_i^*-\mathrm{id}_{H_i}\|_{\mathrm{op}}^2.$$ Consequently, \begin{equation} \label{Control_Degree0_cutoff}\int h_{i,R}(C_ix)\, d\gamma_n(x)=-\frac12 \|h_i\|_{L^2(\gamma_{n_i})}^2+O(\|h_i\|_{L^2(\gamma_{n_i})}(\mathrm{BL}(\mathbf{C},p)-1)+\|h_i\|_{L^2(\gamma_{n_i})}e^{-cR^2}),\end{equation} and therefore, \begin{equation} \label{Upper_BoundL1_AfterCutoff} 2\sum_{i=1}^m p_i\int h_{i,R}(C_ix)\, d\gamma_n=-\epsilon^2+o(\tau^2), \quad \sum_{i=1}^m p_i\Big(\int h_{i,R}(C_ix)\, d\gamma_n\Big)^2=o(\tau^2).\end{equation}

\textit{Step 3.3 (Canceling the projections of order $0,1,2$):}
Set $$U_i=(C_iC_i^*)^{-1/2}C_i, \quad w_i(z)=h_{i,R}((C_iC_i^*)^{1/2}z) \text{ for any } 1 \le i \le m.$$ Then, \begin{equation} \label{Fctw_creates_Projection} U_iU_i^*=\mathrm{id}_{H_i} \text{ and } w_i(U_ix)=h_{i,R}(C_ix) \text{ for any } 1 \le i \le m.\end{equation} On $\{|y| \le R\}$, $$|\log r_i(y)| \le C\max_j \|C_jC_j^*-\mathrm{id}_{H_j}\|_{\mathrm{HS}}(1+R^2) \le C\tau\Big(1+K\log(1/\tau)\Big)=o(1).$$ Consequently, \begin{equation} \label{l2_Combination_cutoff_is_also_small} \sum_{i=1}^m p_i\|w_i\|_{L^2(\gamma_{n_i})}^2=\sum_{i=1}^m p_i\int (h_{i,R})^2r_i\, d\gamma_{n_i}=(1+o(1))\sum_{i=1}^m p_i\|h_{i,R}\|_{L^2(\gamma_{n_i})}^2 \le (1+o(1))\epsilon^2.\end{equation}

Define $\Pi_j$ the $L^2(\gamma_n)$-orthogonal projection onto the space $\mathcal P_{\le j}(H) \cap \mathcal P_{\le j-1}(H)^\perp,$ where $\mathcal P_{\le j}$ consists of polynomials of total degree at most $j$ and $\Pi_j^{(i)}$ the corresponding one in $L^2(\gamma_{n_i})$.\footnote{Equivalently, $$\Pi_jf=\sum_{|\alpha|=j}\langle f,H_\alpha\rangle_{L^2(\gamma_n)}H_\alpha,$$ for the orthonormal multivariate Hermite polynomials $H_\alpha.$}
Observe that $$\int zw_i(z)\, d\gamma_{n_i}(z)=(C_iC_i^*)^{-1/2}\int yh_{i,R}(y)r_i(y)\, d\gamma_{n_i}(y)=(C_iC_i^*)^{1/2}\int yh_i(y)\, d\gamma_{n_i}(y)+e_i,$$ where $$|e_i| \le C \Big(\max_j \|C_jC_j^*-\mathrm{id}_{H_j}\|_{\mathrm{HS}} \|h_i\|_{L^2(\gamma_{n_i})}+\|h_i\|_{L^2(\gamma_{n_i})}e^{-cR^2}\Big).$$ Indeed, $$\begin{array}{lll}
\ds (C_iC_i^*)^{1/2}e_i &=& \ds \int yh_i(y)(r_i(y)-1)\, d\gamma_{n_i}(y)-\int_{\{|y|>R\}}yh_i(y)r_i(y)\, d\gamma_{n_i}(y) \\ \nm 
&& \ds -(C_iC_i^*-\mathrm{id}_{H_i})\int yh_i(y)\, d\gamma_{n_i}(y).
\end{array}$$ The first two terms have the required bounds by \cref{Gaussian_Estimates_Taylor} and Cauchy-Schwarz, while the last one is a consequence of $$\Big|\int yh_i(y)\, d\gamma_{n_i}(y)\Big| \le \|h_i\|_{L^2(\gamma_{n_i})}.$$
By \cref{Nearest_Compatible_Gaussian}, as $\sum_{i=1}^m p_iC_i^*\int yh_i(y)\, d\gamma_{n_i}(y)=0$, $$\sum_{i=1}^m p_iU_i^*\int zw_i(z)\, d\gamma_{n_i}(z) =\sum_{i=1}^m p_iU_i^* e_i.$$ Hence, $$\Big\|\Pi_1\Big(\sum_{i=1}^m p_iw_i \circ U_i\Big)\Big\|_2^2 \le C\Big((\mathrm{BL}(\mathbf{C},p)-1)\epsilon^2+\epsilon^2 e^{-cR^2}\Big)=o(\tau^2).$$ Moreover, for the degrees zero and two, we have $$\sum_{i=1}^m p_i (\|\Pi_0^{(i)}w_i\|_2^2+\|\Pi_2^{(i)}w_i\|_2^2) \le C\big(\epsilon^4+(\mathrm{BL}(\mathbf{C},p)-1)\epsilon^2+\epsilon^2 e^{-cR^2}\Big)=o(\tau^2).$$ 
Indeed, $$\Pi_0^{(i)}w_i=\int h_{i,R}(C_ix)\, d\gamma_n,$$ that was controlled in \cref{Control_Degree0_cutoff}, while for degree two, we first fix a normalized centered quadratic polynomial $Q.$ One has $$\langle w_i,Q\rangle_{L^2(\gamma_{n_i})}=\int h_{i,R}((C_iC_i^*)^{1/2}y)Q(y)\,d\gamma_{n_i}(y)= \int h_{i,R}(y)Q((C_iC_i^*)^{-1/2}y)r_i(y)\, d\gamma_{n_i}(y),$$ and $$Q(z)=\langle Az,z\rangle-\mathrm{Tr}(A) \text{ for a symmetric matrix } A,$$ as it is centered of degree $2.$ 
Furthermore, since $\|Q\|_{L^2(\gamma_{n_i})}^2=2\mathrm{Tr}(A^2)$, $\|A\|_{\mathrm{HS}}=\frac1{\sqrt 2}.$ In particular, $$\begin{array}{lll}
\ds Q(S^{-1/2}y) &=& \ds \langle S^{-1/2}AS^{-1/2}y,y\rangle-\mathrm{Tr}(A)=\langle S^{-1/2}AS^{-1/2}y,y\rangle-\mathrm{Tr}(S^{-1/2}AS^{-1/2}) \\ \\
\nm 
&& +\mathrm{Tr}(A(S^{-1}-I_{n_i})),
\end{array}$$ for any $S \in \mathrm{Sym}_{>0}(n_i)$, so that $$\int h_i(y)Q((C_iC_i^*)^{-1/2}y)\, d\gamma_{n_i}(y)=-\frac12 \mathrm{Tr}\big(A((C_iC_i^*)^{-1}-I_{n_i})\big)\|h_i\|_{L^2(\gamma_{n_i})}^2,$$ with $|\mathrm{Tr}\big(A((C_iC_i^*)^{-1}-I_{n_i})\big)| \le C\sqrt{\mathrm{BL}(\mathbf{C},p)-1}$ for any $1 \le i \le m.$ Then, it suffices to write $$\begin{array}{lll}
\ds \langle w_i,Q\rangle_{L^2(\gamma_{n_i})} &=& \ds\int h_i(y)Q((C_iC_i^*)^{-1/2}y)\, d\gamma_{n_i}(y)+\int h_i(y)Q((C_iC_i^*)^{-1/2}y)\big[r_i(y)-1 \big]\, d\gamma_{n_i}(y) \\ \\ 
&& \ds -\int_{\{|y|>R\}}h_i(y)Q((C_iC_i^*)^{-1/2}y)r_i(y)\, d\gamma_{n_i}(y),
\end{array}$$ with the first integral being of order $\sqrt{\mathrm{BL}(\mathbf{C},p)-1}\|h_i\|_{L^2(\gamma_{n_i})}^2,$ the second of order \\ $\sqrt{\mathrm{BL}(\mathbf{C},p)-1}\|h_i\|_{L^2(\gamma_{n_i})}$ and the third of order $\|h_i\|_{L^2(\gamma_{n_i})}e^{-cR^2}$ by \cref{Gaussian_Estimates_Taylor}. Consequently, $$\begin{array}{lll}
\ds \|\Pi_2^{(i)}w_i\|_2^2 \le C\Big((\mathrm{BL}(\mathbf{C},p)-1) \|h_i\|_{L^2(\gamma_{n_i})}^2+\|h_i\|_{L^2(\gamma_{n_i})}^2 e^{-cR^2}\Big) \quad \forall\, 1 \le i \le m \\ \\
\ds \Longrightarrow \sum_{i=1}^m p_i\|\Pi_2^{(i)}w_i\|_2^2 \le C\Big( (\mathrm{BL}(\mathbf{C},p)-1)\epsilon^2+\epsilon^2 e^{-cR^2} \Big).
\end{array}$$

Using the spectral gap for degrees at least three by \cref{Spectral_Gap_assumption} and what we derived for degrees $0,1$ and $2$ at the level of Hermite polynomials, \textit{i.e.} $$\sum_{k=0}^2 \Big\|\Pi_k\Big(\sum_{i=1}^m p_iw_i \circ U_i\Big)\Big\|_{L^2(\gamma_n)}^2=o(\tau^2),$$ we conclude that \begin{equation} \label{UpperBound_SpectralGap} \begin{array}{lll}
\ds \Big\|\sum_{i=1}^m p_iw_i \circ U_i\Big\|_{L^2(\gamma_n)}^2 &=& \ds \sum_{k=0}^{+\infty}\Big\|\Pi_k\Big(\sum_{i=1}^m p_iw_i \circ U_i\Big)\Big\|_{L^2(\gamma_n)}^2 \\ 
\nm 
&\le& \ds o(\tau^2)+(1-c_0)\sum_{i=1}^m p_i \sum_{k=3}^{+\infty} \|\Pi_k^{(i)}w_i\|_{L^2(\gamma_{n_i})}^2  \\
\nm 
&\le& \ds  (1-c_0)\sum_{i=1}^m p_i \|w_i\|_{L^2(\gamma_{n_i})}^2+o(\tau^2).
\end{array}\end{equation}

\textit{Step 3.4 (The remainder and the quadratic part):} This step is similar to \cite[Step 3 in the proof of Theorem 4.1]{Stability_Extremizable_BL}. 
Define $$\textbf{R}(x)=\Big(1+\sum_{i=1}^m p_ix_i\Big)^2-\prod_{i=1}^m (1+x_i)^{2p_i},$$ for any $x=(x_1,\cdots,x_m) \in [-1,+\infty)^m,$ and $$\tilde Q((u_i)_{1 \le i \le m})=\sum_{i=1}^m p_i\|u_i\|_{L^2(\gamma_{n_i})}^2-\Big\|\sum_{i=1}^m p_iu_i \circ U_i\Big\|_{L^2(\gamma_n)}^2.$$ 
Setting $\nu:=\|\sum_{i=1}^m p_iU_i^*U_i-\mathrm{id}_H\|_{\mathrm{op}}$, we first claim that \begin{equation} \label{Lower_Bound__Form_without_mean}
    \tilde Q((u_i)_{1 \le i \le m}) \ge -\nu \sum_{i=1}^m p_i\|u_i\|_{L^2(\gamma_{n_i})}^2-\Big(\sum_{j=1}^m p_j-1\Big)_+\sum_{i=1}^m p_i\Big(\int u_i\, d\gamma_{n_i}\Big)^2,
\end{equation} for any tuple $(u_i)_{1 \le i \le m}$ such that $u_i \in L^2(\gamma_{n_i})$ for any $1 \le i \le m.$ 
Indeed, $$\sum_{i=1}^m p_i(U_i^*U_i)^{\otimes k} \le \Big(\sum_{i=1}^m p_iU_i^*U_i\Big)\otimes \mathrm{id}_H^{\otimes(k-1)} \le (1+\nu)\mathrm{id}_H^{\otimes k} \quad \forall\, k \ge 1,$$ which implies that for $u_i$ of mean zero, $$\tilde Q((u_i)_{1 \le i \le m}) \ge -\nu\sum_{i=1}^m p_i\|u_i\|_{L^2(\gamma_{n_i})}^2,$$ by decomposing $u_i$ as a sum of Hermite modes of degree $k \ge 1$ and arguing similarly as in \cref{Spectral_Gap_Perp2ndDPoly}. Else, $$\begin{array}{lll}
\ds \tilde Q((u_i)_{1 \le i \le m}) &=& \ds \sum_{i=1}^m p_i\Big\|u_i-\int u_i \, d\gamma_{n_i}\Big\|_{L^2(\gamma_{n_i})}^2-\Big\|\sum_{i=1}^m p_i\Big(u_i \circ U_i-\int u_i\, d\gamma_{n_i}\Big)\Big\|_{L^2(\gamma_n)}^2 \\
\nm 
&& \ds -\Big(\sum_{i=1}^m p_i \int u_i\, d\gamma_{n_i}\Big)^2+\sum_{i=1}^m p_i \Big(\int u_i\, d\gamma_{n_i}\Big)^2  \\ 
\nm
&\ge& \ds -\nu \sum_{i=1}^m p_i\Big\|u_i-\int u_i\, d\gamma_{n_i}\Big\|_{L^2(\gamma_{n_i})}^2 -\Big(\sum_{j=1}^m p_j-1\Big)\sum_{i=1}^m p_i\Big(\int u_i\, d\gamma_{n_i}\Big)^2 \\
\nm 
&\ge& \ds -\nu \sum_{i=1}^m p_i\|u_i\|_{L^2(\gamma_{n_i})}^2 -\Big(\sum_{j=1}^m p_j-1\Big)_+\sum_{i=1}^m p_i\Big(\int u_i\, d\gamma_{n_i}\Big)^2.
\end{array}$$

Let us also notice that using $$U_i^*U_i-C_i^*C_i=C_i^*((C_iC_i^*)^{-1}-\mathrm{id}_{H_i})C_i,$$ we have $$\nu=\Big\|\sum_{i=1}^m p_iU_i^*U_i-\sum_{i=1}^m p_iC_i^*C_i\Big\|_{\mathrm{op}} \le C\max_{1 \le i \le m}\|C_iC_i^*-\mathrm{id}_{H_i}\|_{\mathrm{op}} \le C\tau.$$

The goal is now to show that, for each fixed $\theta>0$, \begin{equation} \label{Remainder_Lower_Bound} \int_{\mathbb{R}^n} \textbf{R}(w_1(U_1x),\cdots,w_m(U_mx))\, d\gamma_n(x) \ge -\theta \sum_{i=1}^m p_i\|w_i\|_{L^2(\gamma_{n_i})}^2-o(\tau^2).\end{equation} For $0<\eta<a<\frac12$, we define $$M_a=\{ x: \max_{1 \le i \le m}|w_i(U_ix)|>a\}, \quad S(x)=\{1 \le i \le m: |w_i(U_ix)|>\eta \}.$$ For $S(x)=S$, we separate the cases between $\sum_{i \in S}p_i>1$ corresponding to the first case of Step 3.2 in the proof of \cite[Theorem 4.1]{Stability_Extremizable_BL} and $\sum_{i \in S}p_i \le 1$ corresponding to the second case.

In the first case, we use the uniform bound on the good factors $|w_j(U_jx)| \le \eta$  for $j \notin S(x)$ and apply the  Brascamp-Lieb inequality to the inputs $$\Big(\gamma_{n_i}(1+h_{i,R})^2 \mathbbm{1}_{\{|h_{i,R}|>\eta\}}\Big)_{i \in S}, \quad (\gamma_{n_j})_{j \notin S}.$$ This bounds from below $$\begin{array}{lll}
\ds \int_{\{x \in M_a:  S(x)=S\}} \textbf{R}(w_1(U_1x),\cdots,w_m(U_mx))\,d\gamma_n(x) \\ \\
\nm
\ds \ge -C_\eta\int_{\{x\in M_a:S(x)=S\}}\prod_{i \in S} \Big(\gamma_{n_i}(C_ix)\big(1+h_{i,R}(C_ix)\big)^2 \mathbbm{1}_{\{|h_{i,R}|>\eta\}}(C_ix) \Big)^{p_i} \prod_{j \notin S}\gamma_{n_j}(C_jx)^{p_j}\, dx, 
\end{array}$$ where we exploited that $\sum_{i=1}^m p_iC_i^*C_i=\mathrm{id}_H$ to obtain that $\prod_{j=1}^m \gamma_{n_j}(C_jx)^{p_j}=\gamma_n(x)$,  by $$-C_\eta \Big(\sum_{j=1}^m p_j\|w_j\|_{L^2(\gamma_{n_j})}^2\Big)^{\sum_{i \in S}p_i},$$ also using that $\mathrm{BL}(\mathbf{C},p)$ is uniformly bounded.
Summing over the regions $\{x\in M_a: S(x)=S\}$, where $\sum_{i \in S}p_i>1$, we obtain that the integral of $R(w_1 \circ U_1,\cdots,w_m \circ U_m)$ over the union of these regions is lower bounded by $$-C_\eta \Big(\sum_{j=1}^m p_j\|w_j\|_{L^2(\gamma_{n_j})}^2\Big)^{1+\alpha}, \quad \alpha=\min_{S: \sum_{i \in S}p_i>1}\Big(\sum_{i \in S}p_i-1\Big)>0.$$

If $\sum_{i \in S}p_i\le 1$, by the arithmetic-geometric mean inequality, $$\prod_{i \in S}(1+x_i)^{p_i} \le 1+\sum_{i \in S}p_ix_i.$$ Then, $$\textbf{R}(x) \ge \Big(1+\sum_{i \in S}p_ix_i+\sum_{j \not \in S}p_jx_j \Big)^2-\Big(1+\sum_{i \in S}p_ix_i\Big)^2 \prod_{j \notin S}(1+x_j)^{2p_j}.$$ In addition, $$\Big| \sum_{j \notin S}p_j w_j(U_jx) \Big| \le \eta \sum_{j \notin S}p_j \text{ and } \prod_{j \notin S}\Big(1+w_j(U_jx)\Big)^{2p_j}=1+2\sum_{j \notin S}p_j w_j(U_jx)+O(\eta^2).$$ Hence, $$\begin{array}{lll}
\ds \textbf{R}\Big[ (w_i(U_ix))_{1 \le i \le m} \Big] &\ge& \ds -2\sum_{j \notin S}p_jw_j(U_jx) \Big(1+\sum_{i \in S}p_iw_i(U_ix) \Big) \sum_{i \in S}p_iw_i(U_ix) +\Big(\sum_{j \notin S}p_jw_j(U_jx) \Big)^2 \\ 
&& \ds -C\eta^2 \Big(1+\sum_{i \in S}p_iw_i(U_ix) \Big)^2 \\ 
&\ge& \ds -C\eta \Big( \Big(\sum_{i \in S}p_iw_i(U_ix)^2 \Big)^{1/2}+\sum_{i \in S}p_i w_i(U_ix)^2 \Big)-C\eta^2 \Big(1+\sum_{i \in S}p_i w_i(U_ix)^2 \Big),
\end{array}$$ since $|\sum_{i \in S}p_iw_i(U_ix)| \le (\sum_{i \in S}p_i w_i(U_ix)^2)^{1/2}.$
On $M_a$, $\sum_{i=1}^m p_i w_i(U_ix)^2 \ge \min_{1 \le i \le m}p_i \cdot a^2$, which implies that $$\textbf{R}\big( w_1(U_1x),\cdots,w_m(U_mx)\big) \ge -C a^{-2}\eta \sum_{i=1}^m p_iw_i(U_ix)^2.$$

Therefore, $$\int_{M_a} \textbf{R}(w_1(U_1x),\cdots,w_m(U_mx))\, d\gamma_n(x) \ge -Ca^{-2}\eta \sum_{j=1}^m p_j\|w_j\|_{L^2(\gamma_{n_j})}^2-C_\eta\Big(\sum_{j=1}^m p_j\|w_j\|_{L^2(\gamma_{n_j})}^2\Big)^{1+\alpha}.$$ 
Now, if $\max_{1 \le i \le m}|x_i| \le a$, $$\textbf{R}(x_1,\cdots,x_m)=\sum_{i=1}^m p_ix_i^2-\Big(\sum_{i=1}^m p_ix_i\Big)^2+O\Big(a\sum_{i=1}^m p_ix_i^2 \Big).$$ 
Integrating the previous estimate implies that $$\begin{array}{lll}
\ds \int_{M_a^c}\textbf{R}(w_1(U_1x),\cdots,w_m(U_mx))\, d\gamma_n(x) &\ge& \ds \tilde Q((w_i^{(a)})_{1 \le i \le m})-Ca\sum_{i=1}^m p_i\|w_i\|_{L^2(\gamma_{n_i})}^2 \\
\nm 
&& \ds -\int_{M_a}\sum_{i=1}^m p_iw_i^{(a)}(U_ix)^2 \, d\gamma_n(x),
\end{array}$$ where $$w_i^{(a)}=w_i\mathbbm{1}_{\{|w_i|\le a\}} \text{ for any } 1 \le i \le m.$$

It then suffices to employ that $$\int_0^{+\infty}\mathbbm{1}_{\{\max_j |x_j|>a\}}\sum_{i=1}^m p_ix_i^2\mathbbm{1}_{|x_i| \le a}\frac{da}{a}=\sum_{i: x_i \ne 0}p_ix_i^2 \log \Big(\frac{\max_j |x_j|}{|x_i|}\Big) \le C\sum_{i=1}^m p_ix_i^2.$$ In particular, $$\int_0^{+\infty}\Big[ \int_{M_a}\sum_{i=1}^m p_iw_i^{(a)}(U_ix)^2\, d\gamma_n(x)\Big]\frac{da}a \le C\sum_{i=1}^m p_i\|w_i\|_{L^2(\gamma_{n_i})}^2,$$ so that for any $r \in (0,1)$, there must exist $a \in [r^2,r]$ such that $$\int_{M_a}\sum_{i=1}^m p_iw_i^{(a)}(U_ix)^2 \, d\gamma_n(x) \le \frac{C}{\log(1/r)}\sum_{i=1}^m p_i\|w_i\|_{L^2(\gamma_{n_i})}^2.$$

Consequently, for any fixed $r \in (0,1)$, considering $\eta=r^6$, there exists $a\in [r^2,r]$ such that $$\begin{array}{lll}
\ds \int \textbf{R}[(w_i(U_ix))_{1 \le i \le m}]\, d\gamma_n(x) &\ge& \ds  \tilde Q\big((w_i^{(a)})_{1 \le i \le m}\big) -\Big(Cr+\frac C{\log(1/r)}+Cr^2\Big)\sum_{j=1}^m p_j\|w_j\|_{L^2(\gamma_{n_j})}^2 \\ 
&& \ds -C_r \Big(\sum_{j=1}^m p_j\|w_j\|_{L^2(\gamma_{n_j})}^2 \Big)^{1+\alpha}.
\end{array}$$
By \cref{Lower_Bound__Form_without_mean}, $$\begin{array}{lll}
\ds \tilde Q((w_i^{(a)})_{1 \le i \le m}) &\ge& \ds -\nu \sum_{i=1}^m p_i\|w_i^{(a)}\|_{L^2(\gamma_{n_i})}^2-\Big(\sum_{j=1}^m p_j-1\Big)_+\sum_{i=1}^m p_i\Big(\int w_i^{(a)}\,d\gamma_{n_i}\Big)^2 \\ 
\nm 
&\ge& \ds -\nu\sum_{i=1}^m p_i\|w_i\|_{L^2(\gamma_{n_i})}^2-o(\tau^2),
\end{array}$$ and $\nu=O(\tau).$
In the second inequality, we used that $$\Big|\int w_i^{(a)}\, d\gamma_{n_i}\Big| \le \Big|\int w_i\, d\gamma_{n_i}\Big|+a^{-1}\|w_i\|_{L^2(\gamma_{n_i})}^2,$$ which implies, since $a \in [r^2;r]$, $$\sum_{i=1}^m p_i\Big(\int w_i^{(a)}\, d\gamma_{n_i}\Big)^2 \le 2\sum_{i=1}^m p_i \Big(\int w_i\, d\gamma_{n_i}\Big)^2+C_r \Big(\sum_{i=1}^m p_i \|w_i\|_{L^2(\gamma_{n_i})}^2\Big)^2=o(\tau^2).$$

For fixed $r$, the term $C_r\Big(\sum_{j=1}^m p_j \|w_j\|_{L^2(\gamma_{n_j})}^2\Big)^{\alpha}$ is  $o(1)$ as $\tau \to 0$ since $\alpha>0$.
Hence, choosing $r>0$ sufficiently small such that $Cr+\frac C{\log(1/r)}+C r^2 <\frac \theta 2$, then considering $\tau$ small enough such that $$C_r\Big(\sum_{j=1}^m p_j \|w_j\|_{L^2(\gamma_{n_j})}^2\Big)^{\alpha} \le \frac\theta 2,$$ we obtain the desired goal.

\textit{Step 3.5 (Conclusion):} Using that $\sum_{i=1}^m p_iC_i^*C_i=\mathrm{id}_H$ and \cref{Fctw_creates_Projection}, we have $$\begin{array}{lll}
\ds \int_{\mathbb{R}^n}\prod_{i=1}^m F_{i,R}(C_ix)^{p_i}\, dx=1+2\sum_{i=1}^m p_i \int h_{i,R}(C_ix)\, d\gamma_n(x)+\Big\|\sum_{j=1}^m p_j w_j \circ U_j\Big\|_{L^2(\gamma_n)}^2 \\ \nm 
\ds -\int_{\mathbb{R}^n}\textbf{R}(w_1(U_1x),\cdots,w_m(U_mx))\, d\gamma_n(x),
\end{array}$$ and $$\bigg|\int_{\mathbb{R}^n}\prod_{i=1}^m F_{i,R}(C_ix)^{p_i}\, dx -\int_{\mathbb{R}^n}\prod_{i=1}^m F_i(C_ix)^{p_i}\, dx \bigg|=o(\tau^2).$$
Thus, by \cref{Upper_BoundL1_AfterCutoff}, \cref{UpperBound_SpectralGap} and \cref{Remainder_Lower_Bound}, $$\begin{array}{lll}
\ds \mathrm{BL}(\mathbf{C},p)-\int_{\mathbb{R}^n}\prod_{i=1}^m F_i(C_ix)^{p_i}\, dx &\ge& \ds \mathrm{BL}(\mathbf{C},p)-\int_{\mathbb{R}^n}\prod_{i=1}^m F_{i,R}(C_ix)^{p_i}\, dx-o(\tau^2) \\
\nm 
&\ge& \ds \mathrm{BL}(\mathbf{C},p)-1+\epsilon^2-(1-c_0+\theta)\sum_{j=1}^m p_j\|w_j\|_{L^2(\gamma_{n_j})}^2-o(\tau^2) \\
\nm
&\ge& \ds \mathrm{BL}(\mathbf{C},p)-1+(c_0-\theta)\epsilon^2-o(\tau^2),
\end{array}$$ using \cref{l2_Combination_cutoff_is_also_small} and absorbing the additional $o(\epsilon^2)$ error into $o(\tau^2).$ We fix $\theta=\frac{c_0}4$, then there are $\tau_0,c_*>0$ independent of $\mathbf{C}$ and $(F_i)_{1 \le i \le m}$, such that $$\mathrm{BL}(\mathbf{C},p)-\int_{\mathbb{R}^n}\prod_{i=1}^m F_i(C_ix)^{p_i}dx \ge c_*(\epsilon^2+\mathrm{BL}(\mathbf{C},p)-1) \text{ whenever } 0<\tau<\tau_0.$$ 
It suffices to choose $\mu,\epsilon_0>0$ small enough such that $\mu+2\epsilon_0^2 \le \tau_0^2$, to conclude the proof of the proposition.

\textbf{Step 4 (Conclusion):}
By contradiction, assume that \cref{Local_Stab_StandardGaussian} does not hold true. Then, there exists a sequence of Brascamp-Lieb data $(\mathbf{C}^{(k)},p)$ that is equivalent to $(\mathbf{C},p)$ with $$\sum_{i=1}^m p_i(C_i^{(k)})^*C_i^{(k)}=\mathrm{id}_H,$$
and a sequence of
probability tuples $F^{(k)}=(F_i^{(k)})_{1 \le i \le m}$ such that $$0<\tilde A_{C^{(k)}}[(F_i^{(k)})_{1 \le i \le m}]=\frac12\sum_{i=1}^m p_i \Big\|\sqrt{F_i^{(k)}/\gamma_{n_i}}-1\Big\|_{L^2(\gamma_{n_i})}^2 \le \frac1k,$$ and \begin{equation} \label{Failure_Along_Seq} 0 \le 1-\frac1{\mathrm{BL}(\mathbf{C}^{(k)},p)}\int_{\mathbb{R}^n}\prod_{i=1}^m F_i^{(k)}( C_i^{(k)}x)^{p_i}\, dx< \frac1k \sum_{i=1}^m p_i\Big\|\sqrt{F_i^{(k)}/\gamma_{n_i}}-1\Big\|_{L^2(\gamma_{n_i})}^2.\end{equation}

We claim that $\mathrm{BL}(\mathbf{C}^{(k)},p) \rightarrow_{k \rightarrow +\infty}1.$ Indeed, \begin{equation} \label{Telescopic_BL}\frac{\ds \Big|\int_{\mathbb{R}^n}\prod_{i=1}^m\gamma_{n_i}(C_i^{(k)}x)^{p_i}\, dx-\int_{\mathbb{R}^n}\prod_{i=1}^m F_i^{(k)}(C_i^{(k)}x)^{p_i}\, dx\Big|}{\mathrm{BL}(\mathbf{C}^{(k)},p)} \le \sum_{i=1}^m \|F_i^{(k)}-\gamma_{n_i}\|_{L^1}^{p_i},\end{equation} by using telescopic sums and applying the inequality $|a^{p_i}-b^{p_i}| \le |a-b|^{p_i}$ for $a,b \ge 0$ as well as the Brascamp-Lieb inequality on each summand. In addition, $$\|F_i^{(k)}-\gamma_{n_i}\|_{L^1}\le \big\|\sqrt{F_i^{(k)}}+\sqrt{\gamma_{n_i}}\big\|_{L^2}\big\|\sqrt{F_i^{(k)}}-\sqrt{\gamma_{n_i}}\big\|_{L^2} \le  2 \big\|\sqrt{F_i^{(k)}/\gamma_{n_i}}-1\big\|_{L^2(\gamma_{n_i})} \le 2\sqrt{\frac 2{p_ik}}.$$ Therefore, as $\int_{\mathbb{R}^n}\prod_{i=1}^m \gamma_{n_i}(C_i^{(k)}x)^{p_i}\, dx=\int_{\mathbb{R}^n}\gamma_n(x)\, dx=1$, summing \cref{Failure_Along_Seq} and \cref{Telescopic_BL} yields $$0 \le 1-\frac1{\mathrm{BL}(\mathbf{C}^{(k)},p)} \le \frac2{k^2}+\sum_{i=1}^m \Big(2\sqrt{\frac 2{p_ik}}\Big)^{p_i}\rightarrow_{k \rightarrow +\infty}0.$$ 

Thus, up to a subsequence, $(\mathbf{C}^{(k)},p)$ converges to a geometric (GS) Brascamp-Lieb datum $(\textbf{G},p)$ by \cref{Compactness_under_NoIndependence}. Consequently, we find $k_0 \ge 1$ such that for any $k \ge k_0,$ $1 \le \mathrm{BL}(\mathbf{C}^{(k)},p) \le 1+\eta$ and $\mathbf{C}^{(k)}$ belongs to a neighborhood of $\textbf{G}$. By \cref{Uniform_Local_GS}, $$\begin{array}{lll}

\ds \frac{\mathrm{BL}(\mathbf{C}^{(k)},p)}k \sum_{i=1}^m p_i \Big\|\sqrt{F_i^{(k)}/\gamma_{n_i}}-1\Big\|_{L^2(\gamma_{n_i})}^2  &\ge& \ds \mathrm{BL}(\mathbf{C}^{(k)},p)-\int_{\mathbb{R}^n}\prod_{i=1}^m F_i^{(k)}(C_i^{(k)}x)^{p_i}\, dx \\
\nm
&\ge& \ds c\Big(\sum_{i=1}^m p_i\Big\|\sqrt{F_i^{(k)}/\gamma_{n_i}}-1\Big\|_{L^2(\gamma_{n_i})}^2+\mathrm{BL}(\mathbf{C}^{(k)},p)-1\Big) \\ 
\nm 
&\ge& \ds c\sum_{i=1}^m p_i \Big\|\sqrt{F_i^{(k)}/\gamma_{n_i}}-1\Big\|_{L^2(\gamma_{n_i})}^2 
\end{array}$$
This clearly provides a contradiction, by dividing both sides by $$\sum_{i=1}^m p_i \Big\|\sqrt{F_i^{(k)}/\gamma_{n_i}}-1\Big\|_{L^2(\gamma_{n_i})}^2$$ and letting $k \rightarrow +\infty.$  
\end{proof}

\begin{corollary}
    Let $(\mathbf{C},p)$ a (GS) Brascamp-Lieb datum. Then, there exists a constant $C(\mathbf{C},p)>0$ such that, for any $(f_i)_{1 \le i \le m}$ integrable with $f_i \ge 0 $ and $0<\int_{\mathbb{R}^{n_i}}f_i<+\infty$, \begin{equation} \label{More_than_quantitative} \begin{array}{lll}
    \ds C(\mathbf{C},p) \Bigg(1-\frac1{\mathrm{BL}(\mathbf{C},p)}\cdot \frac{\ds \int_{\mathbb{R}^n} \prod_{i=1}^m f_i(C_ix)^{p_i}\, dx}{\ds \prod_{i=1}^m \Big(\int_{\mathbb{R}^{n_i}} f_i\Big)^{p_i}}\Bigg) &\ge& \ds \tilde A_C\Big[ \Big(\frac{f_i}{\|f_i\|_{L^1}}\Big)_{1 \le i \le m} \Big] \\
    \nm 
    && \ds +1-\frac1{\mathrm{BL}(\mathbf{C},p)}\cdot \int_{\mathbb{R}^n} \prod_{i=1}^m g_i(C_ix)^{p_i}\, dx,
    \end{array} \end{equation} for any Gaussian tuple $(g_i)_{1 \le i \le m}$ attaining $\tilde A_C\Big[ \Big(\frac{f_i}{\|f_i\|_{L^1}}\Big)_{1 \le i \le m} \Big].$
\end{corollary}

\begin{remark}
    Hence, any Gaussian tuple attaining $\tilde A_C\Big[ \Big(\frac{f_i}{\|f_i\|_{L^1}}\Big)_{1 \le i \le m} \Big]$ for a near-extremizing tuple $(f_i)_{1 \le i \le m}$ is also near-extremizing with the Gaussian deficit being bounded by a constant multiple of the original deficit. 
\end{remark}

\begin{proof}
Assume that there does not exist a constant $K(\mathbf{C},p)>0$ such that $$K(\mathbf{C},p)\Bigg(1-\frac1{\mathrm{BL}(\mathbf{C},p)}\cdot \frac{\ds \int_{\mathbb{R}^n} \prod_{i=1}^m f_i(C_ix)^{p_i}\, dx}{\ds \prod_{i=1}^m \Big(\int_{\mathbb{R}^{n_i}} f_i\Big)^{p_i}}\Bigg) \ge 1-\frac1{\mathrm{BL}(\mathbf{C},p)}\cdot \int_{\mathbb{R}^n} \prod_{i=1}^m g_i(C_ix)^{p_i}\, dx,$$ for any Gaussian tuple $(g_i)_{1 \le i \le m}$ attaining $\tilde A_C\Big[ \Big(\frac{f_i}{\|f_i\|_{L^1}}\Big)_{1 \le i \le m} \Big].$
It suffices to derive a contradiction to prove the corollary, since \cref{Quantitative_Non_Extremizable_Stability} already gives $$ c_{\mathrm{st}}^{-1}\Bigg(1-\frac1{\mathrm{BL}(\mathbf{C},p)}\cdot \frac{\ds \int_{\mathbb{R}^n} \prod_{i=1}^m f_i(C_ix)^{p_i}\, dx}{\ds \prod_{i=1}^m \Big(\int_{\mathbb{R}^{n_i}} f_i\Big)^{p_i}}\Bigg) \ge \tilde A_C\bigg[ \Big(\frac{f_i}{\|f_i\|_{L^1}}\Big)_{1 \le i \le m}\bigg] ,$$ so that summing the two estimates would prove the desired conclusion. 

By assumption, we may choose normalized inputs $(f_i^{(k)})_{1 \le i \le m}$ such that there exists a sequence of Gaussian tuples $(g_i^{(k)})_{1 \le i \le m}$, minimizing the Hellinger distance to $(f_i^{(k)})_{1 \le i\le m}$, with $$1 \ge 1-\frac1{\mathrm{BL}(\mathbf{C},p)} \int_{\mathbb{R}^n}\prod_{i=1}^m g_i^{(k)}(C_ix)^{p_i}\, dx> k \Big(1-\frac1{\mathrm{BL}(\mathbf{C},p)}\int_{\mathbb{R}^n}\prod_{i=1}^m f_i^{(k)}(C_ix)^{p_i}\, dx \Big) \quad \forall\, k \ge 1.$$ In particular, $$1-\frac1{\mathrm{BL}(\mathbf{C},p)}\int_{\mathbb{R}^n}\prod_{i=1}^m f_i^{(k)}(C_ix)^{p_i}\, dx \rightarrow_{k \rightarrow +\infty}0,$$ and by \cref{Quantitative_Non_Extremizable_Stability}, $$\frac12 \sum_{i=1}^m p_i\big\|\sqrt{f_i^{(k)}}-\sqrt{g_i^{(k)}}\big\|_{L^2}^2=\tilde A_C\big[(f_i^{(k)})_{1 \le i \le m}\big] \rightarrow_{k \rightarrow +\infty}0.$$ Then, by the same arguments as in Step 4 of the previous proof, $$\frac{\ds \Big|\int_{\mathbb{R}^n} \prod_{i=1}^m f_i^{(k)}(C_ix)^{p_i}\, dx-\int_{\mathbb{R}^n}\prod_{i=1}^m g_i^{(k)}(C_ix)^{p_i}\, dx\Big|  }{\mathrm{BL}(\mathbf{C},p)} \le \sum_{i=1}^m \|f_i^{(k)}-g_i^{(k)}\|_{L^1}^{p_i} \rightarrow_{k \rightarrow +\infty}0.$$ In particular, writing $$g_i^{(k)}=\gamma_{(A_i^{(k)})^{-1},C_ia^{(k)}},$$ we may use the affine change of variables as in Step 2, to consider a sequence of equivalent Brascamp-Lieb data $(\mathbf{C}^{(k)},p)$ such that $$\sum_{i=1}^m p_i(C_i^{(k)})^*C_i^{(k)}=\mathrm{id}_H, \quad \mathrm{BL}(\mathbf{C}^{(k)},p)=\Big(\int_{\mathbb{R}^n}\prod_{i=1}^m g_i^{(k)}(C_ix)^{p_i}\, dx\Big)^{-1}\mathrm{BL}(\mathbf{C},p) \rightarrow_{k \rightarrow +\infty}1.$$ 
By \cref{Compactness_under_NoIndependence}, if up to subsequence, $C_i^{(k)} \rightarrow_{k \rightarrow +\infty}G_i$ for any $1 \le i \le m$, then the limiting Brascamp-Lieb datum $(\textbf{G},p)$ is geometric and Gaussian-stable. For $k$ sufficiently large, we may therefore apply \cref{Uniform_Local_GS}, which implies that $$\mathrm{BL}(\mathbf{C}^{(k)},p)-\int_{\mathbb{R}^n}\prod_{i=1}^m F_i^{(k)}(C_i^{(k)}x)^{p_i}\, dx \ge c_G\big(\mathrm{BL}(\mathbf{C}^{(k)},p)-1 \big).$$ Here, $F_i^{(k)}(y_i)=(\det A_i^{(k)})^{-1/2}f_i^{(k)}((A_i^{(k)})^{-1/2}y+C_ia_k)$ for any $1 \le i \le m$.  In other words, for $k$ sufficiently large, $$1-\frac1{\mathrm{BL}(\mathbf{C},p)}\int_{\mathbb{R}^n}\prod_{i=1}^m f_i^{(k)}(C_ix)^{p_i}\, dx \ge c_G\Big(1-\frac1{\mathrm{BL}(\mathbf{C},p)}\int_{\mathbb{R}^n}\prod_{i=1}^m g_i^{(k)}(C_ix)^{p_i}\, dx \Big),$$ which provides an obvious contradiction with $1>k c_G$ for $k$ sufficiently large. 
\end{proof}

Let us now conclude the proof of \cref{Equiv_Criterion_GaussianStab}. 

\begin{proof}[Proof of \cref{Equiv_Criterion_GaussianStab}]
By \cref{Intermediate_Implication_GaussianStab}, (ii) implies (i).

Next, to prove that (i) implies (iii), given a probability tuple $f$ choose a nearest compatible Gaussian tuple $g$ by \cref{Nearest_Compatible_Gaussian}. Since $\tilde A_C[f]=D_p(f,g)^2$, \eqref{More_than_quantitative} gives
$D_p(f,g)^2+\delta_{\mathbf C}(g)\le C\,\delta_{\mathbf C}(f)$. Thus, taking the infimum over compatible Gaussian tuples proves (iii).

Finally, to prove that (iii) implies (ii), note that if $\int f=\int g=1$, $$\|f-g\|_{L^1} \le 2\|\sqrt{f}-\sqrt{g}\|_{L^2}.$$
Since $\delta_{\mathbf C}(g)\ge 0$, (iii) and this inequality give
$$\begin{array}{lll}
\ds 1-\frac{\ds \int_H \prod_{i=1}^m f_i(C_ix)^{p_i}\, dx}{\ds \mathrm{BL}(\mathbf{C},p)\prod_{i=1}^m \Big(\int_{H_i}f_i\Big)^{p_i}} &\ge& \ds  c \sum_{i=1}^m p_i \inf_{g_i \in \mathcal G_1(H_i)}\Bigg\|\sqrt{\frac{f_i}{\|f_i\|_{L^1}}}-\sqrt{g_i}\Bigg\|_{L^2(H_i)}^2 \\ 
\nm 
&\ge& \ds \frac c 4 \sum_{i=1}^m p_i \inf_{g_i \in \mathcal G_1(H_i)}\Big\|\frac{f_i}{\|f_i\|_{L^1}}-g_i\Big\|_{L^1(H_i)}^2,
\end{array}$$ so that if $$\int_H \prod_{i=1}^m f_i(C_ix)^{p_i}\, dx \ge (1-\epsilon)\mathrm{BL}(\mathbf{C},p)\prod_{i=1}^m \Big(\int_{\mathbb{R}^{n_i}}f_i\Big)^{p_i},$$ for some $\epsilon>0$, then there exists Gaussians $(\tilde g_i)_{1 \le i \le m}=(\|f_i\|_{L^1}g_i)_{1 \le i \le m}$ with $$\epsilon \ge \frac c 8 p_i \frac{\|f_i-\tilde g_i\|_{L^1(H_i)}^2}{\|f_i\|_{L^1}^2 } \Longrightarrow \|f_i-\tilde g_i\|_{L^1(H_i)} \le \sqrt{\frac 8{p_ic}\epsilon}\cdot \|f_i\|_{L^1},$$ for any $1 \le i \le m$, as desired. 
\end{proof}

\subsection{Sharpness of the square-root rate}

 Choose a non-zero $u \in C_c^\infty(H_i)$ such that $$\int u(y)Q(y)\, d\gamma_{n_i}(y)=0 \quad \text{ for every polynomial } Q \text{ of degree at most two.}$$ For small enough $|t|$, $1+tu>0$ and $$F_{i,t}=\gamma_{n_i}\frac{(1+tu)^2}{1+t^2\|u\|_{L^2(\gamma_{n_i})}^2}, \quad F_{j,t}=\gamma_{n_j} \quad \forall\, j \ne i,$$ are probability densities. Then, we claim that \begin{equation} \label{Perturbed_Hellinger} \inf_{a_i \in H_i, A_i>0 }H^2_{\text{Hellinger}}(F_{i,t},\gamma_{A_i,a_i})=1-\frac1{\sqrt{1+t^2\|u\|_{L^2(\gamma_{n_i})}^2}}=\frac12 \|u\|_{L^2(\gamma_{n_i})}^2 t^2+o(t^2),\end{equation} for all sufficiently small $|t|.$ The second equality follows easily from $$\frac1{\sqrt{1+at^2}}=1-\frac a2t^2+\frac{3a^2}8 t^4+O(t^6).$$

Indeed, writing $$\sqrt{\frac{F_{i,t}}{\gamma_{n_i}}}=\frac{1+tu}{\sqrt{1+t^2\|u\|_{L^2(\gamma_{n_i})}^2}}, \quad \tilde r_{A_i,a_i}=\sqrt{\frac{\gamma_{A_i,a_i}}{\gamma_{n_i}}},$$ we obtain that $$H_{\text{Hellinger}}^2(F_{i,t},\gamma_{A_i,a_i})=1-\frac{\int \tilde r_{A_i,a_i}\, d\gamma_{n_i}+t\int u \cdot \tilde r_{A_i,a_i}\, d\gamma_{n_i}}{\sqrt{1+t^2\|u\|_{L^2(\gamma_{n_i})}^2}}.$$ Let us now show that \begin{equation} \label{Hellinger_Comparison} \Big| \int u \cdot \tilde r_{A_i,a_i}\, d\gamma_{n_i}\Big| \le K\Big(1-\int \tilde r_{A_i,a_i}\, d\gamma_{n_i}\Big)=KH_{\text{Hellinger}}^2(\gamma_{A_i,a_i},\gamma_{n_i}).\end{equation} Indeed, near the standard Gaussian and the zero vector, $$\begin{array}{lll}
\ds \tilde r_{A_i,a_i}(y)=1+\frac12 \langle a_i,y\rangle+\frac14 \Big[\langle (A_i-I_n)y,y\rangle-\mathrm{Tr}(A_i-I_n) \Big]+\tilde{\mathcal R}_{A_i,a_i}(y), \\ \\
\ds  \|\tilde{\mathcal R}_{A_i,a_i}\|_{L^2(\gamma_{n_i})} \le C(|a_i|^2+\|A_i-I_{n_i}\|_{\mathrm{op}}^2).
\end{array}$$ On the one hand, as $u$ is orthogonal to polynomials of degree two, $$\Big| \int u\cdot \tilde  r_{A_i,a_i}\, d\gamma_{n_i}\Big|=\Big| \int u \cdot \tilde{\mathcal R}_{A_i,a_i}\, d\gamma_{n_i}\Big| \le C\|u\|_{L^2(\gamma_{n_i})}\big(|a_i|^2+\|A_i-I_{n_i}\|_{\mathrm{op}}^2\big).$$ On the other hand, $$H_{\text{Hellinger}}^2(\gamma_{n_i},\gamma_{A_i,a_i})=\frac12 \|\tilde r_{A_i,a_i}-1\|_{L^2(\gamma_{n_i})}^2 \ge c\big(|a_i|^2+\|A_i-I_{n_i}\|_{\mathrm{HS}}^2\big),$$ concluding the proof of \cref{Hellinger_Comparison} in the case where $A_i$ is in a neighborhood of $\mathrm{id}_{H_i}$ and $a_i$ is a neighborhood of $0.$ 

Now, $$\int \tilde r_{A_i,a_i}\, d\gamma_{n_i}=\frac{\det(A_i)^{1/4}}{\det((I_{n_i}+A_i)/2)^{1/2}}\exp\Big(-\frac14 \big \langle (I_{n_i}+A_i)^{-1}a_i,a_i\big\rangle\Big),$$ which shows that if the Hellinger distance between $\gamma_{A_{i,k},a_k}$ and $\gamma_{n_i}$ converges to $0$, then $$A_{i,k} \rightarrow_{k \rightarrow +\infty} I_{n_i}, \quad a_{i,k} \rightarrow_{k \rightarrow +\infty} 0.$$ Consequently, outside of the fixed neighborhood that was used in \cref{Gaussian_Estimates_Taylor}, $$H^2_{\text{Hellinger}}(\gamma_{A_i,a_i},\gamma_{n_i}) \ge \eta>0, \text{ while } \Big|\int u \tilde r_{A_i,a_i}\, d\gamma_{n_i}\Big| \le \|u\|_{L^2(\gamma_{n_i})}.$$ This proves up to increasing $K$ that \cref{Hellinger_Comparison} holds. 

Hence, $$\begin{array}{lll}
\ds \int \tilde r_{A_i,a_i}\, d\gamma_{n_i}+t \int u \cdot \tilde r_{A_i,a_i}\, d\gamma_{n_i} &\le& \ds \int \tilde r_{A_i,a_i}\, d\gamma_{n_i}+|t|K\Big(1-\int \tilde r_{A_i,a_i}\, d\gamma_{n_i}\Big) \\ 
\nm 
&\le& \ds 1-(1-|t|K)\Big(1-\int \tilde r_{A_i,a_i}\, d\gamma_{n_i}\Big) \le 1,
\end{array}$$ as $|t|K \le 1.$

In addition, note that a non-trivial geometric (GS) Brascamp-Lieb datum $(\textbf{G},p)$ satisfies that $p_i<1$ for any $1 \le i \le m.$ Indeed, if there is some $1 \le i \le m$ such that $p_i=1$, then for some non-zero $v \in \mathrm{Ran}(G_i^*G_i)$, $$|v|^2=\sum_{j=1}^m p_j\langle G_j^*G_jv,v\rangle=|v|^2+\sum_{j \ne i} p_j |G_jv|^2 \Longrightarrow G_j^*G_jv=0 \quad \forall\, j \ne i.$$ This imposes existence of an independent line contradicting the (GS) property of $(\textbf{G},p).$

Let $(\mathbf{C},p)$ be a (GS) Brascamp-Lieb datum. We choose centered normalized Gaussian tuples $(g_i^{(k)})_{1 \le i \le m}$, for $k \ge 1$ with $$\int_{\mathbb{R}^n}\prod_{i=1}^m g_i^{(k)}(C_ix)^{p_i}\, dx \rightarrow_{k \rightarrow +\infty}\mathrm{BL}(\mathbf{C},p).$$ 
Applying the change of variables of Step 2, we obtain an equivalent data $(\textbf{D}^{(k)},p)$ with $$\sum_{j=1}^m p_j(D_j^{(k)})^*D_j^{(k)}=\mathrm{id}_H, \quad \delta_k:=\mathrm{BL}(\textbf{D}^{(k)},p)-1 \rightarrow_{k \rightarrow +\infty}0.$$ 
By \cref{Datum_Stability}, $$\Big\|D_i^{(k)}(D_i^{(k)})^*-\mathrm{id}_{H_i}\Big\|_{\mathrm{HS}}=O(\sqrt{\delta_k}).$$ \cref{Compactness_under_NoIndependence} gives as limit a geometric (GS) Brascamp-Lieb datum, which in particular implies that $p_i<1$ for any $1 \le i \le m.$ Moreover, $$\int_{\mathbb{R}^n}\prod_{j=1}^m F_{j,t}(D_j^{(k)}x)^{p_j}\, dx=\frac{\ds \int_{H_i}(1+tu)^{2p_i} \, d\gamma_{D_i^{(k)}(D_i^{(k)})^*}}{(1+t^2\|u\|^2_{L^2(\gamma_{n_i})})^{p_i}}.$$ By \cref{Gaussian_Estimates_Taylor} and the choice of $u$, $$\int_{H_i} u\, d\gamma_{D_i^{(k)}(D_i^{(k)})^*}=O(\delta_k), \quad \int_{H_i}u^2 \, d\gamma_{D_i^{(k)}(D_i^{(k)})^*}=\|u\|_{L^2(\gamma_{n_i})}^2+O(\sqrt{\delta_k}).$$ By Taylor expansion, which is uniform as $u$ is bounded, $$\int_{\mathbb{R}^n}\prod_{j=1}^m F_{j,t}(D_j^{(k)}x)^{p_j}\, dx=1-2p_i(1-p_i)\|u\|_{L^2(\gamma_{n_i})}^2t^2+O(|t|\delta_k+t^2\sqrt{\delta_k}+|t|^3).$$ 
Choose $t_l \downarrow 0$ and $k_l \uparrow +\infty$ so that $\delta_{k_l} \le t_l^4.$ It follows that $$1-\frac1{\mathrm{BL}(\textbf{D}^{(k_l)},p)}\int_{\mathbb{R}^n}\prod_{j=1}^m F_{j,t_l}(D_j^{(k_l)}x)^{p_j}\, dx=2p_i(1-p_i)\|u\|_{L^2(\gamma_{n_i})}^2t_l^2+o(t_l^2).$$ Going back to the original datum $(\mathbf{C},p)$ by equivalence to obtain normalized inputs $(f_i^{(l)})_{1 \le i \le m}$ and together with \cref{Perturbed_Hellinger}, $$\frac1{\tilde A_C[(f_j^{(l)})_{1 \le j \le m}]}\Big(1-\frac1{\mathrm{BL}(\mathbf{C},p)}\int_{\mathbb{R}^n}\prod_{j=1}^m f_j^{(l)}(C_jx)^{p_j}\, dx \Big) \rightarrow_{l \rightarrow +\infty} 4(1-p_i)>0.$$ In particular, an estimate of the form $$1-\frac1{\mathrm{BL}(\mathbf{C},p)}\cdot \frac{\ds \int_{\mathbb{R}^n}\prod_{i=1}^m f_i(C_ix)^{p_i}\, dx}{\ds \prod_{i=1}^m (\int_{\mathbb{R}^{n_i}}f_i)^{p_i}} \ge c \tilde A_C\Big[\Big(\frac{f_i}{\|f_i\|_{L^1}}\Big)_{1 \le i \le m} \Big]^\alpha,$$ for $\alpha<1$, cannot hold with a positive constant $c>0.$

\printbibliography

\end{document}

%% file: comands.tex
\usepackage[T1]{fontenc} % To switch to the T1 encoding
\usepackage{lmodern} % To switch to Latin Modern
\rmfamily % To load Latin Modern Roman and enable the following NFSS declarations.
\DeclareFontShape{T1}{lmr}{b}{sc}{<->ssub*cmr/bx/sc}{}
\DeclareFontShape{T1}{lmr}{bx}{sc}{<->ssub*cmr/bx/sc}{}
\usepackage{lipsum}
\usepackage{mathtools}
\usepackage{amsmath}
\usepackage{amssymb}
\usepackage{tikz}
\usetikzlibrary{matrix,positioning,decorations.pathreplacing,calc}
\usetikzlibrary{
decorations.text,%
decorations.markings,%
shadows}
\usepackage{adjustbox}
\usepackage{graphicx} 

\usepackage{caption}
\usepackage{subcaption}

\usepackage{dsfont} % for 1 bbmath
\usepackage[format=hang]{caption}

\usepackage[normalem]{ulem}

\usepackage{bm}

\usepackage[
sorting=nty,
maxnames=99,
maxalphanames=5,
natbib=true,
sortcites]{biblatex}

\DeclareNameAlias{default}{family-given}

\graphicspath{{figures/}}

\AtEveryBibitem{% Clean up the bibtex rather than editing it
 \clearfield{url}
 \clearfield{issn}
 \clearfield{isbn}
 \clearfield{urldate}
 
 \ifentrytype{book}{
  \clearfield{pages}}{% 
 }
}

\usepackage{xargs}                      % Use more than one optional parameter in a new commands
\usepackage[prependcaption,textsize=tiny,textwidth=3cm]{todonotes}
\newcommandx{\unsure}[2][1=]{\todo[linecolor=red,backgroundcolor=red!25,bordercolor=red,#1]{#2}}
\newcommandx{\change}[2][1=]{\todo[linecolor=blue,backgroundcolor=blue!25,bordercolor=blue,#1]{#2}}
\newcommandx{\info}[2][1=]{\todo[linecolor=OliveGreen,backgroundcolor=OliveGreen!25,bordercolor=OliveGreen,#1]{#2}}
\newcommandx{\improvement}[2][1=]{\todo[linecolor=black,backgroundcolor=black!25,bordercolor=black,#1]{#2}}
\newcommandx{\thiswillnotshow}[2][1=]{\todo[disable,#1]{#2}}
\usepackage{amsthm}
\usepackage[noabbrev,capitalize]{cleveref}
\crefname{equation}{}{}

\newtheorem{theorem}{Theorem}[section]
\newtheorem{lemma}[theorem]{Lemma}
\newtheorem{proposition}[theorem]{Proposition}
\newtheorem{corollary}[theorem]{Corollary}

\theoremstyle{definition}
\newtheorem{definition}[theorem]{Definition}
\newtheorem{example}[theorem]{Example}

\newtheorem{remark}[theorem]{Remark}

\crefname{assumption}{Assumption}{Assumptions}
\crefname{definition}{Definition}{Definitions}
\crefname{corollary}{Corollary}{Corollaries}
\crefname{enumi}{item}{items}
\usepackage{fancyhdr}

\fancypagestyle{plain}{%
\fancyhead[C]{}
\fancyfoot[C]{}

}
\fancypagestyle{nosection}{%
\fancyhead[CE]{}
\fancyhead[CO]{}
\fancyfoot[CE,CO]{\thepage}
}
\newcommand{\nm}{\noalign{\smallskip}}
\newcommand{\ds}{\displaystyle}

\DeclareMathOperator{\R}{\mathbb{R}}

\renewcommand{\tilde}{\widetilde}
\renewcommand{\hat}{\widehat}

\renewcommand{\qedsymbol}{$\blacksquare$}

\usepackage{fancyhdr}

\fancypagestyle{plain}{%
\fancyhead[C]{}
\fancyfoot[C]{}

}
\fancypagestyle{nosection}{%
\fancyhead[CE]{}
\fancyhead[CO]{}
\fancyfoot[CE,CO]{\thepage}
}
\renewcommand{\epsilon}{\varepsilon}

\renewcommand{\tilde}{\widetilde}
\renewcommand{\hat}{\widehat}

\usepackage{tcolorbox}
\usetikzlibrary{tikzmark,calc}

\usepackage{enumerate}
\usepackage{upgreek}